\documentclass[hidelinks,nohypdvips]{siamart220329}
\usepackage[T1]{fontenc}
\usepackage[utf8]{inputenc}
\usepackage{amssymb,mathtools,mathrsfs}
\usepackage{booktabs,graphicx,multirow}
\usepackage{microtype}
\usepackage{xcolor}
\usepackage{placeins,needspace}
\usepackage[sort,nocompress,space,noadjust]{cite}

\newcommand{\eff}{\mathrm{eff}}
\DeclareMathOperator{\Op}{Op}
\newcommand{\ii}{\mathrm{i}}
\numberwithin{equation}{section}
\numberwithin{figure}{section}
\numberwithin{table}{section}
\numberwithin{theorem}{section}
\newsiamthm{assumption}{Assumption}
\newsiamremark{remark}{Remark}
\makeatletter
\newcommand{\aliascurrentequation}[1]{%
  \begingroup
  \edef\@currentlabel{\p@equation\theequation}%
  \edef\cref@currentlabel{[equation][\number\value{equation}][\number\value{section}]\p@equation\theequation}%
  \label{#1}%
  \endgroup
}
\makeatother
\headers{Localized States and Fourier Truncation}{H. Chen, K. Jiang, L. Meng, and P. Zhang}
\title{Localized Approximate Eigenfunctions and Fourier Truncation for Incommensurate Schr\"odinger Operators\thanks{\textbf{Funding:} L.~Meng acknowledges support from the National Key Research and Development Program of China (Grant No.~2025YFA1016800). The work of K.~Jiang and P.~Zhang was supported by the National Natural Science Foundation of China (NSFC) under Grant No.~12288101. H.~Chen was partially supported by the Hubei Province Postdoctoral Talent Introduction Project (No.~2024HBBHJD061) and the China Postdoctoral Science Foundation (No.~2025M773049).}}
\author{Haifan Chen\thanks{Wuhan Institute for Math \& AI, Wuhan University, Wuhan 430072, China\hfill\break
  (\email{haifan.chen@whu.edu.cn}, Haifan Chen; \email{kaijiang@whu.edu.cn}, Kai Jiang;
  \email{pwzhang@whu.edu.cn}, Pingwen Zhang).}
  \and Kai Jiang\footnotemark[2]
  \and Long Meng\thanks{Center for Interdisciplinary Applied Mathematics and Institute of Fundamental and Transdisciplinary Research, Zhejiang University, China
  (\email{longmeng@zju.edu.cn}).}
  \and Pingwen Zhang\footnotemark[2]}
\begin{document}
\maketitle
\begin{abstract}
In this paper, we investigate quantum states of incommensurate Schrödinger operators using the irrational-window-filter projection method (IWFPM) and local effective theory. Theoretically, we establish a connection between the two approaches to provide a mathematical understanding of the localized states computed by IWFPM. We extend the local effective approximation to repeated centers and match its Fourier indices with those of IWFPM. For this extended construction, we establish a residual estimate and provide quantitative guidance for Fourier truncation. As an application, we study a one-dimensional Schrödinger operator with a Gaussian-comb potential. We first test the localized approximate eigenfunctions obtained from local effective theory by evaluating their physical residuals, finding numerical behavior consistent with the theoretical estimate. For small mismatch parameters, the effective energies and local wavefunction profiles agree closely with independently computed finite IWFPM eigenpairs. Over larger physical intervals, the IWFPM densities exhibit repeated peaks near the locations predicted by the extended local effective construction. The two approaches also show closely matching Fourier-mass distributions, and the IWFPM results support the theoretical prediction for Fourier truncation widths. For larger mismatch parameters, the localized approximations have large physical residuals, whereas IWFPM still produces numerical approximations with small residuals on the tested intervals and different spatial profiles.
\end{abstract}

\begin{keywords}
incommensurate Schr\"{o}dinger operators,
irrational-window-filter projection method,
local effective theory,
localized approximate eigenfunctions,
Fourier truncation
\end{keywords}

\begin{MSCcodes}
35J10, 65D15, 81-08, 81Q20
\end{MSCcodes}

\section{Introduction}
Incommensurate structures arise in a wide range of physical systems. Representative examples include quasicrystals and incommensurately modulated crystals, which exhibit long-range order without lattice periodicity \cite{SheBleGraCah84,DeB19}, while lattice mismatch or relative twist in layered materials can give rise to moiré patterns \cite{BisMac11a,WooBriEckMaLuGuoLinYuCaoGorKreParPonKatGorWatTanCasGaoGeiNov14}. Incommensurability can also be realized in ultracold-atom experiments, where optical lattices with incommensurate periods provide a controllable platform for studying quasiperiodic potentials \cite{RoaDerFalFatForZacModModIng08}. In quantum systems, such incommensurability can significantly affect energy spectra and the spatial structure of quantum states \cite{KohSutTan87,CarMasLusKax20}.

Schrödinger Hamiltonians with mismatched periodic structures provide a representative class of continuum models for incommensurate quantum systems \cite{CanMasMenPolQua25}:
\begin{equation}\label{eq:physical-model}
H_\alpha=-\frac12\Delta_x+V\bigl(x,(1+\alpha)x\bigr),
\qquad x\in\mathbb R^d,\quad \alpha\in\mathbb R\setminus\mathbb Q.
\end{equation}
Here, \(V\in C^\infty(\mathbb R^d\times\mathbb R^d;\mathbb R)\) is \(\mathcal L\)-periodic in each variable, where \(\mathcal L\subset\mathbb R^d\) is a lattice. When the mismatch $\alpha=\varepsilon$ is small, the Hamiltonian admits a two-scale representation with the slow variable $X=\varepsilon x$. For commensurate systems, translation symmetry allows Bloch theory to decompose the infinite-space spectral problem into a family of independent eigenvalue problems on a periodic unit cell. When the irrational mismatch destroys the common translation lattice, however, this global Bloch decomposition is no longer available \cite{HeGuoMaGao24}. This creates two challenges: characterizing the spectrum and quantum-state structure becomes more difficult mathematically, while numerical computations can no longer be reduced directly to independent eigenvalue problems on a fixed unit cell.

In the small-detuning regime, fixing the slow variable \(X\) yields a periodic reference Hamiltonian, whose local Bloch spectral data can be used to develop effective descriptions of the incommensurate Hamiltonian. Earlier studies of periodic operators subject to slowly varying perturbations combined Bloch theory with semiclassical analysis to develop effective spectral models and theories of electron dynamics \cite{GerMarSjo91,PanSpoTeu03}. For two-scale electronic Hamiltonians, Cancès and Meng developed an asymptotic analysis of the density of states using operator-valued semiclassical methods \cite{CanMen23}. Subsequently, Cancès et al. used harmonic-oscillator approximations near critical points of local Bloch bands to explain numerically observed oscillations in the density of states of incommensurate Schrödinger operators \cite{CanMasMenPolQua25}. The density of states, however, does not directly describe the spatial structure of individual quantum states. More recently, Meng constructed an effective Hamiltonian from local Bloch spectral and projector data, obtained spatially localized approximate eigenfunctions of the original Hamiltonian, and established a rigorous \(L^2\) residual estimate under suitable local spectral assumptions \cite{Men26}.

From a computational perspective, commensurate supercell approximations permit periodic methods but introduce rational-approximation errors and may require very large cells \cite{JiaLiZha25,MasLusOrt17}. The projection method (PM) instead represents quasiperiodic functions through periodic functions in higher dimensions and permits FFT-based computations \cite{JiaLiZha24,JiaZha14}. Plane-wave approaches also treat continuum incommensurate eigenproblems without supercell approximations \cite{ZhoCheZho19}, while reduced projection methods exploit the concentration of Fourier coefficients to reduce the retained modes \cite{GaoXuYan25,WanCheZhoZhoMas25}. However, irregular Fourier index sets may still require FFT computations on larger parent grids. The irrational-window-filter projection method (IWFPM) addresses this difficulty by selecting Fourier modes within an irrational window and using an index-shift transform to perform FFT computations on a reduced grid \cite{JiaLiMaZhaZhaZho25}. It thus provides an efficient framework for computing finite eigenpairs of incommensurate Schrödinger operators.

The local effective theory and IWFPM approach the same incommensurate Hamiltonian from different directions. The former constructs localized approximate eigenfunctions using Bloch data near a selected critical point, while the latter computes finite eigenpairs through a Fourier representation of the original Hamiltonian. Connecting these two representations provides a way to understand the Fourier structure of localized states and guide the choice of the IWFPM truncation parameters.

We establish this connection by periodizing the localized construction of \cite{Men26} across repeated slow-variable centers and aligning their Bloch phases. The resulting function admits a periodic parent representation and satisfies a normalized mean-square residual estimate. Its microscopic and slow Fourier indices correspond to the IWFPM indices through an explicit transformation. Our analysis further predicts the slow-index window width for a prescribed Fourier-mass tolerance. When the mismatch $\alpha=\varepsilon$ is sufficiently small, this width scales as $\varepsilon^{-1/2}$, providing quantitative guidance for Fourier truncation in IWFPM.

We examine these results using the one-dimensional Gaussian-comb model of \cite{CanMasMenPolQua25}, with two selected extrema of the local Bloch bands. For four small irrational mismatch parameters, the complete localized construction $Q_{012}$ yields the smallest direct physical residuals, while independently computed finite IWFPM eigenpairs show close agreement in energy and local wavefunction profiles. The periodized construction also reproduces the repeated localization centers observed in the IWFPM calculations. In Fourier space, the two constructions have closely matching mass distributions, and the Hessian-based prediction gives the same four integer truncation parameters as the numerical IWFPM results. A direct IWFPM calculation using one of the predicted widths further illustrates its practical use in selecting the truncation parameter.

We further consider three larger mismatch parameters using the local Bloch data and effective quantities from the small-mismatch calculations. At these parameters, the localized approximations have large physical residuals, whereas the finite IWFPM calculations still produce approximations with small residuals on the tested intervals. The selected IWFPM states exhibit markedly different degrees of spatial concentration across the three examples, as quantified by their inverse participation ratios.

The remainder of this paper is organized as follows. Section~\ref{sec:methods} presents the local effective construction and IWFPM, establishes their Fourier correspondence through periodization, and derives a quantitative slow-index truncation estimate. Section~\ref{sec:numerical-results} reports the Gaussian-comb experiments, including direct residual tests, energy and wavefunction comparisons, Fourier-mass and truncation tests, and larger-mismatch examples. Section~\ref{sec:conclusion} concludes the paper.

\Needspace{13\baselineskip}
\section{Local Effective Construction and Projection Methods}\label{sec:methods}
\subsection{Effective Hamiltonian and localized approximate eigenfunctions}
\label{sec:effective-localized}
We first consider the Hamiltonian $H_\alpha$ in \eqref{eq:physical-model}
with a small mismatch $\alpha=\varepsilon$, where $0<\varepsilon\ll1$,
and write $H_\varepsilon$ for the resulting operator. Throughout Section~\ref{sec:methods},
$V$ is a real smooth function on $\mathbb T^d\times\mathbb T^d$,
where $\mathbb T^d=\mathbb R^d/\mathbb Z^d$ has unit volume.
The two-scale potential
\[
\mathcal V(x,X):=V(x,x+X)
\]
is one-periodic in every component of $x$ and $X$. For fixed $X$, its local
Bloch family is
\begin{equation}\label{eq:bloch-family}
h(k,X)=\frac12(-\ii\nabla_x+k)^2+\mathcal V(x,X),
\qquad (k,X)\in[-\pi,\pi)^d\times\mathbb T^d.
\end{equation}
It acts on $L^2(\mathbb T^d)$ with domain $H^2(\mathbb T^d)$.
Its eigenvalues are labeled so that
\[
E_1(k,X)\le E_2(k,X)\le\cdots.
\]
The localized construction combines a periodic Bloch mode with an effective
envelope, followed by correctors and a cutoff. Here we consider a simple
isolated Bloch eigenvalue at a nondegenerate critical point of its band.

\begin{assumption}[Nondegenerate critical point]\label{ass:critical}
For some band index $j$ and a point $(k_0,X_0)$, the eigenvalue
$e_0=E_j(k_0,X_0)$ of $h(k_0,X_0)$ is simple and isolated. Moreover,
\[
\nabla_{k,X}E_j(k_0,X_0)=0,
\qquad D:=\nabla_{k,X}^2E_j(k_0,X_0)
\]
is either positive or negative definite.
\end{assumption}

The selected band and a normalized Bloch eigenfunction $\varphi(k,X)$
are smooth near $(k_0,X_0)$. Writing $w=\varphi(k_0,X_0)$, we have
\begin{equation}\label{eq:local-band-expansion}
E_j(k,X)=e_0+\frac12
\begin{pmatrix}k-k_0\\X-X_0\end{pmatrix}^{\!T}
D\begin{pmatrix}k-k_0\\X-X_0\end{pmatrix}
+O\bigl(|k-k_0|^3+|X-X_0|^3\bigr).
\end{equation}

This expansion defines the quadratic effective symbol
\[
f^{\eff}(\kappa,Y)=\frac12
\begin{pmatrix}\kappa\\Y\end{pmatrix}^{\!T}
D\begin{pmatrix}\kappa\\Y\end{pmatrix}.
\]
To include the coupling to the complementary Bloch spectrum, set
\[
P^\parallel=|\varphi\rangle\langle\varphi|,
\qquad P^\perp=I-P^\parallel,
\qquad h_e=h-e_0,
\qquad h_e^\perp=P^\perp h_eP^\perp.
\]
Here $|\varphi\rangle\langle\varphi|f=\langle\varphi,f\rangle\varphi$,
and the periodic inner product is conjugate-linear in its first argument.
A subscript $0$ denotes evaluation at $(k_0,X_0)$; in particular,
$P_{k_a,0}^\perp=(\partial_{k_a}P^\perp)(k_0,X_0)$ and
$P_{X_a,0}^\perp=(\partial_{X_a}P^\perp)(k_0,X_0)$.
The inverse of $h_{e,0}^\perp$ is taken on $\operatorname{Ran}P_0^\perp$.
Meng's scalar correction is
\begin{equation}\label{eq:scalar-M}
\widetilde M
=\sum_{a=1}^d\left\langle w,
\operatorname{Im}\!\left(P_{X_a,0}^\perp h_{e,0}^\perp P_{k_a,0}^\perp\right)w
\right\rangle,
\qquad\operatorname{Im}(B)=\frac{B-B^*}{2\ii}.
\end{equation}
The effective Hamiltonian is
\begin{equation}\label{eq:Heff}
\mathcal H_{\eff}
=\mathcal F^{-1}\Op_1^{\mathrm W}(f^{\eff})\mathcal F+\widetilde M
=\frac12\begin{pmatrix}-\ii\nabla_y\\y\end{pmatrix}^{\!T}
D\begin{pmatrix}-\ii\nabla_y\\y\end{pmatrix}+\widetilde M,
\end{equation}
with the mixed products interpreted in Weyl order.
Let $s=1$ for positive definite $D$ and $s=-1$ for negative definite $D$,
and let $\omega_1,\ldots,\omega_d>0$ be the symplectic eigenvalues of $sD$.
The quadratic part is unitarily equivalent to $s$ times a sum of harmonic
oscillators \cite[Remark~7.3]{Men26}. We choose the normalized eigenpair $(\mu_\star,v_\star)$ of the effective Hamiltonian corresponding to the oscillator level, with the zero-excitation Gaussian mode $v_\star$
\begin{equation}\label{eq:effective-pair}
\mathcal H_{\eff}v_\star=\mu_\star v_\star,
\qquad\|v_\star\|_{L^2(\mathbb R^d)}=1,
\qquad\mu_\star=\widetilde M+\frac{s}{2}\sum_{a=1}^d\omega_a.
\end{equation}
For $d=1$, this corresponds to the $n=0$ harmonic-oscillator level, and $\omega_1=\sqrt{\det D}$, recovering the oscillator formula
used in Section~\ref{sec:numerical-results}. The corresponding effective energy is
\begin{equation}\label{eq:effective-energy}
E_{\eff}=e_0+\varepsilon\mu_\star.
\end{equation}

We construct profiles in the independent variables $(x,y)$.
For smooth periodic $a$ and Schwartz $b$, write
$(a\otimes b)(x,y)=a(x)b(y)$ and
$(A\otimes B)(a\otimes b)=Aa\otimes Bb$.
Set $D_y=-\ii\nabla_y$. With multi-indices $\beta,\gamma\in\mathbb N_0^d$,
introduce the two operators
\begin{equation}\label{eq:C12}
\begin{aligned}
\mathcal C_1
&=\sum_{a=1}^d\bigl[(\partial_{k_a}h_e)_0\otimes D_{y_a}
+(\partial_{X_a}h_e)_0\otimes y_a\bigr],\\
\mathcal C_2
&=\frac12\sum_{|\beta|+|\gamma|=2}\frac{1}{\beta!\gamma!}
(\partial_k^\beta\partial_X^\gamma h_e^\perp)_0
\otimes\bigl(D_y^\beta y^\gamma+y^\gamma D_y^\beta\bigr).
\end{aligned}
\end{equation}
For $d=1$, the operator $\mathcal C_2$ takes the explicit form
\[
\mathcal C_2=\frac12\left[(\partial_k^2h_e^\perp)_0\otimes D_y^2+(\partial_k\partial_Xh_e^\perp)_0\otimes(D_y y+yD_y)+(\partial_X^2h_e^\perp)_0\otimes y^2\right].
\]
\Needspace{7\baselineskip}
The leading profile and the first two correctors of \cite[(3.18)--(3.26)]{Men26}
are
\begin{subequations}\label{eq:U012}
\begin{align}
U_0&=w\otimes v_\star,\label{eq:U0}\\*
U_1&=-\sum_{a=1}^d\bigl[
(P_0^\perp P_{k_a,0}^\perp w)\otimes D_{y_a}v_\star
+(P_0^\perp P_{X_a,0}^\perp w)\otimes y_av_\star\bigr],\label{eq:U1}\\*
U_2&=-\bigl((h_{e,0}^\perp)^{-1}P_0^\perp\otimes I\bigr)
\bigl(\mathcal C_2U_0+\mathcal C_1U_1\bigr).\label{eq:U2}
\end{align}
\end{subequations}

Choose $\chi\in C_c^\infty(\mathbb R^d;[0,1])$ with
\begin{equation}\label{eq:chi-support}
\chi(z)=1\quad(|z|\le1),\qquad\chi(z)=0\quad(|z|\ge2).
\end{equation}
For the quadratic case, define Meng's cutoff exponent and cutoff by
\begin{equation}\label{eq:chi-scaled}
s_d=\tfrac12+\tfrac1{80d},\qquad
\chi_\varepsilon(x)=
\chi\!\left(\varepsilon^{s_d}\left(x-\frac{X_0}{\varepsilon}\right)\right).
\end{equation}
Thus $s_1=41/80$. The cutoff radius is slightly larger than the
$O(\varepsilon^{-1/2})$ envelope width. To map the tensor-product profiles in \eqref{eq:U012} to scalar functions of the physical variable $x$, we define the reconstruction operator $\mathcal R_\varepsilon$ by
\begin{equation}\label{eq:physical-reconstruction}
(\mathcal R_\varepsilon U)(x)
=
\varepsilon^{d/4}\chi_\varepsilon(x)
e^{\mathrm i k_0\cdot(x-X_0/\varepsilon)}
U\left(
x,\sqrt{\varepsilon}
\left(x-\frac{X_0}{\varepsilon}\right)
\right).
\end{equation}
The localized approximations with zero, one, and
two correctors are then
\begin{subequations}\label{eq:Q-states}
\begin{align}
Q_0
&=\mathcal R_\varepsilon U_0,
\label{eq:Q0}\\
Q_{01}
&=\mathcal R_\varepsilon
\left(U_0+\sqrt{\varepsilon}U_1\right),
\label{eq:Q01}\\
Q_{012}
&=\mathcal R_\varepsilon
\left(
U_0+\sqrt{\varepsilon}U_1+\varepsilon U_2
\right).
\label{eq:Q012}
\end{align}
\end{subequations}
\begin{theorem}[Specialization of Theorem~7.2 in \cite{Men26}]\label{thm:residual}
Under Assumption~\ref{ass:critical}, let $(\mu_\star,v_\star)$ be the
oscillator eigenpair in \eqref{eq:effective-pair}. For $\alpha=\varepsilon$
and sufficiently small $\varepsilon$,
\[
\|(H_\alpha-E_{\eff})Q_{012}\|_{L^2(\mathbb R^d)}=O(\varepsilon^{5/4}),
\qquad
\|Q_{012}\|_{L^2(\mathbb R^d)}=1+O(\sqrt\varepsilon).
\]
\end{theorem}
The lower-order constructions $Q_0$ and $Q_{01}$ are introduced for the
comparisons below, whereas the residual estimate applies to $Q_{012}$.

\begin{remark}[Higher-order local information]\label{rem:higher-order}
Under Assumption~\ref{ass:critical}, the selected Bloch band and its spectral projector are smooth near $(k_0,X_0)$, allowing higher-order local expansions. These expansions can be used to develop additional correctors $U_3,U_4,\ldots$, which may improve the residual under suitable quantitative and localization estimates \cite[Remark~3.4]{Men26}. In this work, we retain the quadratic effective Hamiltonian and the first two correctors.
\end{remark}

\begin{remark}[Nonzero commensurate references]\label{rem:commensurate}
The local effective construction can also be formulated around a nonzero commensurate reference. Let $\alpha_{\mathrm{ref}}=p/q\in\mathbb Q$, with $p$ and $q$ coprime, and write $\alpha=\alpha_{\mathrm{ref}}+\eta$, where $0<\eta\ll1$. Define
\[
\mathcal V_{\mathrm{ref}}(x,X)
=V\bigl(x,(1+\alpha_{\mathrm{ref}})x+X\bigr).
\]
Then
\[
H_\alpha=-\frac12\Delta_x+
\mathcal V_{\mathrm{ref}}(x,\eta x).
\]
For each fixed $X$, the potential $\mathcal V_{\mathrm{ref}}(\cdot,X)$ is $q$-periodic in $x$, so the corresponding local Bloch family is defined on a period-$q$ cell. Provided the required local spectral assumptions hold, the effective construction can be formulated using $\eta$ as the small parameter and the Bloch data of this reference family.
\end{remark}

\subsection{Projection method and IWFPM discretization}
\label{sec:pm-iwfpm}
The projection method (PM) provides a higher-dimensional periodic representation of quasiperiodic functions and thereby yields a numerical framework for approximating eigenpairs of $H_\alpha$. We first recall the definitions of projection matrices and quasiperiodic functions from \cite{JiaZha14,JiaLiZha24,JiaLiMaZhaZhaZho25}.

\begin{definition}[Projection matrix]\label{def:projection-matrix}
A matrix $P\in\mathbb R^{d\times n}$ is called a \emph{projection matrix} if it has rank $d$ and its $n$ column vectors are linearly independent over $\mathbb Q$.
\end{definition}

\begin{definition}[Quasiperiodic function]\label{def:quasiperiodic-function}
A function $u:\mathbb R^d\to\mathbb C$ is called \emph{quasiperiodic} if it can be written as
\[
u(\boldsymbol x)=\mathscr U(P^T\boldsymbol x),
\]
where $P$ is a projection matrix and $\mathscr U$ is a continuous function on $\mathbb T^n=\mathbb R^n/\mathbb Z^n$, called the \emph{periodic parent function} of $u$.
\end{definition}

The Fourier coefficients of the periodic parent function $\mathscr U$ and the Fourier--Bohr coefficients of $u$ are defined, respectively, by
\[
\widehat{\mathscr U}_{\boldsymbol k}
=\int_{\mathbb T^n}\mathscr U(\boldsymbol y)e^{-2\pi\ii\boldsymbol k\cdot\boldsymbol y}\,d\boldsymbol y,
\qquad
\widehat u_{\boldsymbol q}
=\lim_{R\to\infty}\frac1{(2R)^d}
\int_{[-R,R]^d}u(\boldsymbol x)e^{-\ii\boldsymbol q\cdot\boldsymbol x}\,d\boldsymbol x.
\]
\begin{lemma}[{\cite[Lemma~2.3]{JiaLiMaZhaZhaZho25}}]\label{lem:fourier-bohr}
For a quasiperiodic function $u(\boldsymbol x)=\mathscr U(P^T\boldsymbol x)$,
\[
\widehat u_{2\pi P\boldsymbol k}=\widehat{\mathscr U}_{\boldsymbol k},
\qquad \boldsymbol k\in\mathbb Z^n.
\]
\end{lemma}
Consequently, the generalized Fourier series of $u$ is given, in the mean-square sense, by
\[
u(\boldsymbol x)=\sum_{\boldsymbol k\in\mathbb Z^n}
\widehat{\mathscr U}_{\boldsymbol k}e^{2\pi\ii(P\boldsymbol k)\cdot\boldsymbol x}.
\]

For the two-scale Hamiltonian considered here, we specialize the general projection framework of \cite{JiaLiMaZhaZhaZho25} to $n=2d$, with projection matrix $P=(I_d,(1+\alpha)I_d)$. Write $\boldsymbol k=(k_1,k_2)\in\mathbb Z^d\times\mathbb Z^d$. To compare with the localized approximations in Section~\ref{sec:effective-localized}, we include the Bloch quasi-momentum $k_0$ of the selected critical point and write $\psi(x)=e^{\ii k_0\cdot x}\mathscr U(P_\alpha^Tx)$. The corresponding Fourier expansion is
\begin{equation}\label{eq:shifted-fourier-representation}
\psi(x)=\sum_{(k_1,k_2)\in\mathbb Z^{2d}}
\widehat{\mathscr U}_{k_1,k_2}
 e^{\ii[k_0+2\pi(k_1+(1+\alpha)k_2)]\cdot x}.
\end{equation}

\begin{figure}[htbp]
\centering
\includegraphics[width=0.80\linewidth]{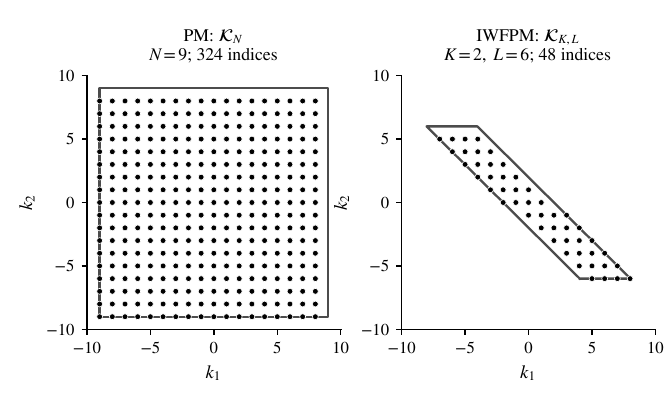}
\caption{The rectangular index set $\mathcal K_N$ used in PM (left) and the hyperparallelogram index set $\mathcal K_{K,L}$ used in IWFPM (right). The displayed cutoffs are illustrative.}
\label{fig:pm-iwfpm-index-sets}
\end{figure}

Given $N\in\mathbb N$, PM truncates the parent Fourier expansion to the index cube
\[
\mathcal K_N:=[-N,N)^{2d}\cap\mathbb Z^{2d}.
\]
Since PM computes discrete Fourier coefficients from a periodic parent function, it can use the FFT on a regular parent grid \cite{JiaLiZha24}. For quasiperiodic Schr\"odinger eigenproblems, the Fourier coefficients are observed to be concentrated in a narrow hyperparallelogram region along the $P\boldsymbol k=0$ direction \cite{JiaLiMaZhaZhaZho25}. Let $K,L\in\mathbb N$. For the projection matrix $P_\alpha$, the irrational-window index set defined in \cite[Section~3.1]{JiaLiMaZhaZhaZho25} takes the form
\begin{equation}\label{eq:iwfpm-index-set}
\mathcal K_{K,L}:=\bigl\{(k_1,k_2)\in\mathbb Z^{2d}:
k_2\in[-L,L)^d,\ k_1+(1+\alpha)k_2\in[-K,K)^d\bigr\}.
\end{equation}
The IWFPM index set retains $(2K)^d(2L)^d$ Fourier modes, compared with $(2N)^{2d}$ for PM. Figure~\ref{fig:pm-iwfpm-index-sets} illustrates the two index sets for $d=1$, with $4KL$ and $4N^2$ modes, respectively.

Following \cite[Secs.~3.2--3.3]{JiaLiMaZhaZhaZho25}, we introduce the bijective index-shift~map
\[
\varrho:\mathcal K_{K,L}\longrightarrow\mathcal K_{K,L}^{*},
\qquad
\varrho(k_1,k_2)=(k_1\bmod 2K,\;k_2\bmod 2L),
\]
where
\[
\mathcal K_{K,L}^{*}
=\{0,\ldots,2K-1\}^d\times\{0,\ldots,2L-1\}^d.
\]
The modulo operations act componentwise. The corresponding discrete Fourier transform is $F_{K,L}=T_\varrho F_*$, where $F_*$ is the standard forward transform on the $(2K)^d\times(2L)^d$ parent grid and $T_\varrho$ reorders its coefficients according to $\varrho^{-1}$.

The $k_0$-shifted IWFPM eigenproblem takes the form
\begin{equation}\label{eq:iwfpm-eigenproblem}
H_{K,L}(k_0)\widetilde{\mathscr U}_I=\lambda_I\widetilde{\mathscr U}_I,
\end{equation}
with
\begin{equation}\label{eq:iwfpm-matrix}
H_{K,L}(k_0)
=\Lambda_{K,L}(k_0)+F_{K,L}V_{K,L}F_{K,L}^{-1},
\end{equation}
where
\[
\begin{aligned}
\Lambda_{K,L}(k_0)
&=\frac12\operatorname{diag}\!\left(
|k_0+2\pi P\boldsymbol k|^2
\right)_{\boldsymbol k\in\mathcal K_{K,L}},\\
V_{K,L}
&=\operatorname{diag}\!\left(V\left(\frac{a}{2K},\frac{b}{2L}\right)\right)_{(a,b)\in\mathcal K_{K,L}^{*}}.
\end{aligned}
\]
Here \(F_{K,L}\) is the IWFPM discrete Fourier transform defined above, mapping values on the periodic parent grid to Fourier coefficients indexed by \(\mathcal K_{K,L}\). The potential term can therefore be applied using FFTs and pointwise multiplication on the parent grid. The corresponding IWFPM eigenfunction is given by
\begin{equation}\label{eq:iwfpm-reconstruction}
u_I(x)=\sum_{\boldsymbol k\in\mathcal K_{K,L}}
(\widetilde{\mathscr U}_I)_{\boldsymbol k}
 e^{\ii[k_0+2\pi(P\boldsymbol k)]\cdot x}.
\end{equation}

Unlike the local effective construction in Section~\ref{sec:effective-localized},
IWFPM discretizes the original Hamiltonian $H_\alpha$
at the prescribed mismatch parameter without relying
on a small-parameter asymptotic expansion.

\subsection{Connection between local effective theory and IWFPM}
\label{sec:lattice-fourier-correspondence}
We now connect the localized construction of Section~\ref{sec:effective-localized} with the Fourier representation used in IWFPM.
Since
\[
h(k,X+n)=h(k,X),\qquad n\in\mathbb Z^d,
\]
the construction can be repeated at $X_n=X_0+n$ using $U_0$ and its two correctors $U_1,U_2$. Set
\[
U=U_0+\sqrt\varepsilon U_1+\varepsilon U_2.
\]
Let $Q_{012}^{(n)}$ be obtained from \eqref{eq:Q012} by replacing $X_0$ with $X_n$ in the reconstruction \eqref{eq:physical-reconstruction}. Aligning their Bloch phases, we define
\begin{equation}\label{eq:phase-aligned-lattice}
\widetilde Q_\varepsilon^{\mathrm{lat}}(x)
=\sum_{n\in\mathbb Z^d}e^{\ii k_0\cdot(X_n-X_0)/\varepsilon}Q_{012}^{(n)}(x).
\end{equation}
To express this lattice sum through a periodic parent function, define
\begin{equation}\label{eq:periodic-parent}
S_\varepsilon(x,X)=\varepsilon^{d/4}\sum_{n\in\mathbb Z^d}
\chi\left(\varepsilon^{s_d-1}(X-X_0-n)\right)
U\left(x,\frac{X-X_0-n}{\sqrt\varepsilon}\right).
\end{equation}
Here $\chi$ and $s_d$ are specified in \eqref{eq:chi-support} and \eqref{eq:chi-scaled}, respectively. By construction,
\[
\widetilde Q_\varepsilon^{\mathrm{lat}}(x)
=e^{\ii k_0\cdot(x-X_0/\varepsilon)}S_\varepsilon(x,\varepsilon x).
\]
We use the mean-square norm
\[
\|f\|_{B^2}^2:=\lim_{R\to\infty}\frac1{(2R)^d}
\int_{[-R,R]^d}|f(x)|^2\,dx,
\]
whenever the limit exists.

\begin{theorem}[Periodization and mean-square residual]\label{thm:periodization}
Suppose Assumption~\ref{ass:critical} holds. For sufficiently small positive irrational $\varepsilon$, we have $S_\varepsilon\in C^\infty(\mathbb T^{2d})$, and the lattice function $\widetilde Q_\varepsilon^{\mathrm{lat}}$ satisfies
\begin{equation}\label{eq:periodized-residual}
\begin{aligned}
\|\widetilde Q_\varepsilon^{\mathrm{lat}}\|_{B^2}
=\varepsilon^{d/2}\bigl(1+O(\sqrt{\varepsilon})\bigr),\qquad
\frac{
\|(H_\varepsilon-E_{\mathrm{eff}})
\widetilde Q_\varepsilon^{\mathrm{lat}}\|_{B^2}
}{
\|\widetilde Q_\varepsilon^{\mathrm{lat}}\|_{B^2}
}
\le C\varepsilon^{5/4},
\end{aligned}
\end{equation}
where $E_{\mathrm{eff}}$ is given by \eqref{eq:effective-energy}, and $C$ is independent of sufficiently small $\varepsilon$.
\end{theorem}

\begin{proof}
Let $x_n=X_n/\varepsilon$, and denote by $Q_{012}^{(n)}$ the localized approximation centered at $x_n$. By the periodicity of $V$ in the slow variable, the local Bloch data at $X_n$ agree with those at $X_0$. Thus, Theorem~\ref{thm:residual} gives, uniformly in $n\in\mathbb Z^d$,
\[
\begin{aligned}
\|(H_\varepsilon-E_{\mathrm{eff}})Q_{012}^{(n)}\|_{L^2(\mathbb R^d)}
=O(\varepsilon^{5/4}),\quad 
\|Q_{012}^{(n)}\|_{L^2(\mathbb R^d)}
=1+O(\sqrt{\varepsilon}).
\end{aligned}
\]
The constants in these estimates can be chosen independently of $n$, since the same local data are used at every center.
Next, by the definition \eqref{eq:chi-scaled} of the cutoff function,
\[
\operatorname{supp}Q_{012}^{(n)}
\subset x_n+[-2\varepsilon^{-s_d},2\varepsilon^{-s_d}]^d.
\]
Distinct centers satisfy
\[
\|x_n-x_m\|_\infty
\ge\varepsilon^{-1}>4\varepsilon^{-s_d},
\qquad n\ne m,
\]
for sufficiently small $\varepsilon$. Hence their supports are pairwise disjoint:
\begin{equation}\label{eq:disjoint-supports}
\operatorname{supp}Q_{012}^{(n)}
\cap\operatorname{supp}Q_{012}^{(m)}
=\varnothing,\qquad n\ne m.
\end{equation}

By the periodicity of the profiles and reindexing in \eqref{eq:periodic-parent}, we have $S_\varepsilon\in C^\infty(\mathbb T^{2d})$. The mean-square identity for irrational $\varepsilon$ \cite[Section~4]{JiaLiZha24} ensures that both the lattice function and its residual have well-defined $B^2$ norms. Consequently,
\[
\begin{aligned}
\|\widetilde Q_\varepsilon^{\mathrm{lat}}\|_{B^2}^2
&=\lim_{R\to\infty}\frac1{(2R)^d}
\int_{[-R,R]^d}
|\widetilde Q_\varepsilon^{\mathrm{lat}}(x)|^2\,dx\\
&=\lim_{R\to\infty}\frac1{(2R)^d}
\sum_{n\in\mathbb Z^d}
\int_{[-R,R]^d}
|Q_{012}^{(n)}(x)|^2\,dx\\
&=\lim_{R\to\infty}\frac1{(2R)^d}
\sum_{\substack{n\in\mathbb Z^d\\x_n\in[-R,R]^d}}
\int_{[-R,R]^d}
|Q_{012}^{(n)}(x)|^2\,dx\\
&=\lim_{R\to\infty}\frac1{(2R)^d}
\sum_{\substack{n\in\mathbb Z^d\\x_n\in[-R,R]^d}}
\|Q_{012}^{(n)}\|_{L^2(\mathbb R^d)}^2.
\end{aligned}
\]
Here the third equation holds since, for fixed $\varepsilon$, the cutoff definition \eqref{eq:chi-scaled} and the spacing of the centers imply that only $O(R^{d-1})$ localized profiles intersect the boundary of $[-R,R]^d$. The last equation follows from the fact that their $L^2$ norms are uniformly bounded by Theorem~\ref{thm:residual}, so replacing the truncated integrals by full $L^2$ norms introduces an $O(R^{-1})$ error after normalization by $(2R)^d$.

For fixed $\varepsilon$, the number of centers in $[-R,R]^d$ is $(2\varepsilon R+O(1))^d$. Using the uniform single-center norm estimate, we obtain
\[
\begin{aligned}
\|\widetilde Q_\varepsilon^{\mathrm{lat}}\|_{B^2}^2
&=\lim_{R\to\infty}\frac1{(2R)^d}
\sum_{\substack{n\in\mathbb Z^d\\x_n\in[-R,R]^d}}
\bigl(1+O(\sqrt{\varepsilon})\bigr)\\
&=\varepsilon^d\bigl(1+O(\sqrt{\varepsilon})\bigr).
\end{aligned}
\]
Since $H_\varepsilon$ is a local differential operator, the residuals of the localized functions also have pairwise disjoint supports. Arguing as above and using Theorem~\ref{thm:residual}, we obtain
\[
\begin{aligned}
\|(H_\varepsilon-E_{\mathrm{eff}})
\widetilde Q_\varepsilon^{\mathrm{lat}}\|_{B^2}^2
&\quad=\lim_{R\to\infty}\frac1{(2R)^d}
\sum_{n\in\mathbb Z^d}
\int_{[-R,R]^d}
|(H_\varepsilon-E_{\mathrm{eff}})
Q_{012}^{(n)}(x)|^2\,dx\\
&\quad\le C\varepsilon^{d+5/2}.
\end{aligned}
\]
Combining these estimates proves \eqref{eq:periodized-residual}.
\end{proof}

We now relate the periodic parent $S_\varepsilon$ to the Fourier representation of IWFPM. Let
\[
b_{\ell,\varepsilon}(y)
=\int_{\mathbb T^d}U(x,y)e^{-2\pi\ii\ell\cdot x}\,dx
\]
denote the microscopic Fourier coefficients of $U$.
Using \eqref{eq:periodic-parent} and the change of variables
$X-X_0-n=\sqrt{\varepsilon}\,y$, we obtain
\begin{equation}\label{eq:lattice-slow-fourier-coeff}
\widehat S_\varepsilon(\ell,r)=\varepsilon^{3d/4}e^{-2\pi\ii r\cdot X_0}\int_{\mathbb R^d}\chi(\varepsilon^{s_d-1/2}y)
b_{\ell,\varepsilon}(y)e^{-2\pi\ii\sqrt{\varepsilon}\,r\cdot y}\,dy.
\end{equation}
The periodic parent therefore has the Fourier expansion
\[
S_\varepsilon(x,X)
=\sum_{\ell,r\in\mathbb Z^d}
\widehat S_\varepsilon(\ell,r)
e^{2\pi\ii(\ell\cdot x+r\cdot X)}.
\]
Substituting $X=\varepsilon x$ into the Fourier expansion of $S_\varepsilon$ and using the physical reconstruction, we obtain
\[
\widetilde Q_\varepsilon^{\mathrm{lat}}(x)
=e^{-\ii k_0\cdot X_0/\varepsilon}
\sum_{\ell,r\in\mathbb Z^d}\widehat S_\varepsilon(\ell,r)
e^{\ii[k_0+2\pi(\ell+\varepsilon r)]\cdot x}.
\]

To compare the two Fourier representations, set $\alpha=\varepsilon$ in the IWFPM expansion \eqref{eq:shifted-fourier-representation}. The corresponding physical Fourier frequencies are
\[
k_0+2\pi[k_1+(1+\varepsilon)k_2].
\]
Comparing these with the frequencies $k_0+2\pi(\ell+\varepsilon r)$ in the expansion of $\widetilde Q_\varepsilon^{\mathrm{lat}}$, we obtain
\begin{equation}\label{eq:lattice-iwfpm-index-correspondence}
\ell=k_1+k_2,\qquad r=k_2.
\end{equation}
For irrational $\varepsilon$, the physical Fourier frequencies are uniquely indexed. Under this correspondence, the IWFPM index set \eqref{eq:iwfpm-index-set} becomes
\[
\left\{(\ell,r)\in\mathbb Z^{2d}:
r\in[-L,L)^d,\quad \ell+\varepsilon r\in[-K,K)^d\right\}.
\]
Thus, $L$ truncates the slow Fourier index $r$, while $K$ bounds the physical Fourier frequencies relative to the Bloch carrier $k_0$.

Since $U_0=w\otimes v_\star$ in \eqref{eq:U0}, the leading dependence of $\widehat S_\varepsilon(\ell,r)$ on the slow index $r$ is determined by $\widehat v_\star(2\pi\sqrt{\varepsilon}\,r)$. This leads to the following estimate for the slow-index Fourier truncation.

\begin{proposition}[Slow-index Fourier truncation]\label{prop:slow-index-cutoff}
Under Assumption~\ref{ass:critical}, for $0<\delta<1$ and $L\in\mathbb N$, set $W_L=[-L,L)^d\cap\mathbb Z^d$ and define
\[
L_\delta(\varepsilon):=\min\left\{L\in\mathbb N:
\frac{\sum_{\ell\in\mathbb Z^d,\;r\in W_L}|\widehat S_\varepsilon(\ell,r)|^2}
{\sum_{\ell,r\in\mathbb Z^d}|\widehat S_\varepsilon(\ell,r)|^2}\ge 1-\delta\right\}.
\]
Then, as $\varepsilon\to0$, uniformly for
$r\in\mathbb Z^d$,
\begin{equation}\label{eq:slow-index-mass-asymptotic}
\sum_{\ell\in\mathbb Z^d}
|\widehat S_\varepsilon(\ell,r)|^2
=
\varepsilon^{3d/2}
\left|\mathcal F_y[v_\star]
(2\pi\sqrt{\varepsilon}\,r)\right|^2
+O(\varepsilon^{3d/2+1}),
\end{equation}
where $\mathcal F_y$ denotes the Fourier transform in $y$. Moreover,
\begin{equation}\label{eq:slow-cutoff-asymptotic}
L_\delta(\varepsilon)
=\frac{C_\delta}{\sqrt{\varepsilon}}+O(1),
\end{equation}
where $C_\delta>0$ is determined by the Fourier distribution of $v_\star$.
\end{proposition}
\begin{proof}
For the periodized profile $S_\varepsilon$, define the normalized slow-index Fourier mass by
\[
p_\varepsilon(r):=
\frac{
\displaystyle\sum_{\ell\in\mathbb Z^d}
|\widehat S_\varepsilon(\ell,r)|^2
}{
\displaystyle\sum_{\ell,n\in\mathbb Z^d}
|\widehat S_\varepsilon(\ell,n)|^2
}.
\]
Let $c_\varepsilon(y)=\chi(\varepsilon^{\sigma_d}y)$, where $\sigma_d=s_d-\frac12=\frac1{80d}$, and $\xi_r=2\pi\sqrt{\varepsilon}\,r$. Since $U_0=w\otimes v_\star$ and $U_1,U_2$ are orthogonal to $w$ in the microscopic variable, \eqref{eq:lattice-slow-fourier-coeff} gives
\[
\sum_{\ell\in\mathbb Z^d}|\widehat S_\varepsilon(\ell,r)|^2
=\varepsilon^{3d/2}\bigl(|\mathcal F_y[c_\varepsilon v_\star](\xi_r)|^2
+\varepsilon\|\mathcal F_y[c_\varepsilon(U_1+\sqrt{\varepsilon}U_2)](\cdot,\xi_r)\|_{L^2(\mathbb T^d)}^2\bigr),
\]
Thus, the cross terms between $U_0$ and the correctors vanish after summing over the microscopic Fourier indices.
The zero-excitation mode of the quadratic effective Hamiltonian \eqref{eq:Heff} has the Gaussian form
\[
v_\star(y)=c_\star e^{-y^TZy/2},
\qquad Z=Z^T,\quad \operatorname{Re}Z>0,
\]
where $Z$ is determined by the Hessian $D$. Its Fourier transform satisfies
\[
|\mathcal F_y[v_\star](\xi)|^2
\propto e^{-\xi^T\operatorname{Re}(Z^{-1})\xi}.
\]
Since \(v_\star\) is Gaussian and \(c_\varepsilon=1\) for \(|y|\le\varepsilon^{-\sigma_d}\), we have \[
\sup_{\xi\in\mathbb R^d}
\left|
\mathcal F_y[c_\varepsilon v_\star](\xi)
-\mathcal F_y[v_\star](\xi)
\right|
\le
\|(1-c_\varepsilon)v_\star\|_{L^1(\mathbb R^d)}
=O(\varepsilon^N),
\qquad \forall N>0.
\]
Moreover, the rapid decay of $U_1$ and $U_2$
in $y$ implies
\[
\sup_{\xi\in\mathbb R^d}
\left\|
\mathcal F_y\big[c_\varepsilon(U_1+\sqrt{\varepsilon}U_2)\big](\cdot,\xi)
\right\|_{L^2(\mathbb T^d)}
=O(1).
\] Combining these estimates with the
Fourier-mass identity above proves
\eqref{eq:slow-index-mass-asymptotic},
uniformly for $r\in\mathbb Z^d$.

To establish the truncation-width estimate, we first compute the total Fourier mass. The same cutoff argument as in \eqref{eq:disjoint-supports} shows that the summands in \eqref{eq:periodic-parent} have pairwise disjoint supports in \(X\) for sufficiently small \(\varepsilon\). Parseval's identity then gives
\[
\begin{aligned}
\sum_{\ell,r\in\mathbb Z^d}
|\widehat S_\varepsilon(\ell,r)|^2
&=\int_{\mathbb T^{2d}}
|S_\varepsilon(x,X)|^2\,dx\,dX\\
&=\varepsilon^{d/2}
\int_{\mathbb T^d}
\sum_{n\in\mathbb Z^d}
\int_{[0,1)^d}
\left|
(c_\varepsilon U)\left(
x,\frac{X-X_0-n}{\sqrt{\varepsilon}}
\right)
\right|^2\,dX\,dx\\
&=\varepsilon^d
\int_{\mathbb T^d}\int_{\mathbb R^d}
|c_\varepsilon(y)U(x,y)|^2\,dy\,dx.
\end{aligned}
\]
The last equality follows from the change of variables $y=(X-X_0-n)/\sqrt{\varepsilon}$, since the transformed integration cells partition $\mathbb R^d$ as $n$ ranges over $\mathbb Z^d$. Moreover, the orthogonality of $U_0$ to $U_1,U_2$ in the microscopic variable gives
\[
\sum_{\ell,r\in\mathbb Z^d}|\widehat S_\varepsilon(\ell,r)|^2
=\varepsilon^d\bigl(\|c_\varepsilon v_\star\|_{L^2(\mathbb R^d)}^2
+\varepsilon\|c_\varepsilon(U_1+\sqrt{\varepsilon}U_2)\|_{L^2(\mathbb T^d\times\mathbb R^d)}^2\bigr).
\]
Since $\|c_\varepsilon v_\star\|_{L^2(\mathbb R^d)}\to1$ and the corrector norm remains bounded, the correctors contribute $O(\varepsilon^{d+1})$ to the total Fourier mass. By the nonnegative Fourier-mass decomposition above, their contribution to the normalized mass of any slow-index window is $O(\varepsilon)$, uniformly in $L$. The cutoff affects $v_\star$ only for $|y|\ge\varepsilon^{-\sigma_d}$, where the Gaussian and its derivatives decay rapidly. Integration by parts and summation over the sampled frequencies therefore give
\[
\varepsilon^{d/2}\sum_{r\in\mathbb Z^d}
\left|\mathcal F_y[(1-c_\varepsilon)v_\star](\xi_r)\right|^2=o(\varepsilon^2).
\]
Since the total sampled Gaussian mass is of order $\varepsilon^{-d/2}$, the Cauchy--Schwarz inequality shows that the cutoff changes the normalized Fourier mass by $o(\varepsilon)$, uniformly in $L$. Consequently,
\[
\begin{aligned}
\sum_{r\in W_L}p_\varepsilon(r)
&=
\frac{
\displaystyle\sum_{r\in W_L}
|\mathcal F_y[v_\star](\xi_r)|^2
}{
\displaystyle\sum_{r\in\mathbb Z^d}
|\mathcal F_y[v_\star](\xi_r)|^2
}
+O(\varepsilon).
\end{aligned}
\]

Since $|\mathcal F_y[v_\star](2\pi t)|^2$ is a smooth, rapidly decaying Gaussian, partitioning the integration domains into cubes $\sqrt{\varepsilon}(r+[0,1)^d)$ and using the integrability of its gradient give the following Riemann-sum estimates, uniformly for bounded $\sqrt{\varepsilon}L$:
\[
\begin{aligned}
\varepsilon^{d/2}\sum_{r\in W_L}
\left|\mathcal F_y[v_\star](2\pi\sqrt{\varepsilon}\,r)\right|^2
&=\varepsilon^{d/2}\int_{[-L,L]^d}
\left|\mathcal F_y[v_\star](2\pi\sqrt{\varepsilon}\,t)\right|^2\,dt+O(\sqrt{\varepsilon})\\
&=\int_{[-\sqrt{\varepsilon}L,\sqrt{\varepsilon}L]^d}
\left|\mathcal F_y[v_\star](2\pi t)\right|^2\,dt+O(\sqrt{\varepsilon}),\\
\varepsilon^{d/2}\sum_{r\in\mathbb Z^d}|\mathcal F_y[v_\star](\xi_r)|^2
&=\int_{\mathbb R^d}|\mathcal F_y[v_\star](2\pi t)|^2\,dt+O(\sqrt{\varepsilon}).
\end{aligned}
\]
Dividing these estimates yields
\[
\begin{aligned}
\sum_{r\in W_L}p_\varepsilon(r)
&=
\frac{
\displaystyle\int_{[-\sqrt{\varepsilon}L,\sqrt{\varepsilon}L]^d}
|\mathcal F_y[v_\star](2\pi t)|^2\,dt
}{
\displaystyle\int_{\mathbb R^d}
|\mathcal F_y[v_\star](2\pi t)|^2\,dt
}
+O(\sqrt{\varepsilon}).
\end{aligned}
\]
Finally, let $C_\delta>0$ be uniquely determined by
\[
\int_{[-C_\delta,C_\delta]^d}
|\mathcal F_y[v_\star](2\pi t)|^2\,dt
=
(1-\delta)
\int_{\mathbb R^d}
|\mathcal F_y[v_\star](2\pi t)|^2\,dt.
\]

Near $C_\delta$, each additional Fourier layer corresponds to a Gaussian mass of order $\sqrt{\varepsilon}$. Thus, the uniform $O(\sqrt{\varepsilon})$ error and the minimality of $L_\delta(\varepsilon)$ imply
\[
L_\delta(\varepsilon)
=\frac{C_\delta}{\sqrt{\varepsilon}}+O(1).
\]

This completes the proof.
\end{proof}

\section{Numerical experiments}
\label{sec:numerical-results}

We use the one-dimensional Gaussian two-scale benchmark of \cite{CanMasMenPolQua25},
\begin{equation}\label{eq:numerical-gaussian-potential}
  \begin{gathered}
  V(z_1,z_2)=P_1(z_1)+P_2(z_2),\qquad
  P_j(z)=\sum_{R\in\mathbb Z}v_j(z-R),\\
  v_j(z)=-\frac{A_j}{\sigma_j\sqrt{2\pi}}
                e^{-z^2/(2\sigma_j^2)},
  \end{gathered}
\end{equation}
with $A_1=7$, $A_2=5$, and $\sigma_1=\sigma_2=0.05$.
For the small-mismatch experiments in Sections~\ref{sec:numerical-direct}
--\ref{sec:fourier-structure}, we set the physical mismatch parameter $\alpha=\varepsilon_j$, where
\begin{equation}\label{eq:numerical-eps-sequence}
  \varepsilon_j=\frac{\varepsilon_0}{2^j},\qquad
  j=0,1,2,3,\qquad
  \varepsilon_0=\frac{\sqrt5-1}{200}.
\end{equation}
We construct two families of localized approximate eigenfunctions using
local spectral data from different bands of the associated Bloch family.
We first test their direct residuals, then compare the resulting energies
and physical states with finite IWFPM eigenpairs, and finally examine their
two-scale Fourier structure. Section~\ref{sec:larger-mismatch} examines three larger mismatch parameters using
the same Case B local Bloch data and effective quantities,
and compares the resulting localized approximations with
finite IWFPM calculations.

\Needspace{9\baselineskip}
For each selected IWFPM eigenvalue $\lambda_*$, let $\lambda_j$ denote the ordered eigenvalues of the finite IWFPM matrix and define
\begin{equation}\label{eq:near_degenerate_cluster}
J_\delta=\{j:|\lambda_j-\lambda_*|<\delta\},\qquad\delta=10^{-6}.
\end{equation}
When $J_\delta$ contains more than one index, we consider linear combinations of the corresponding IWFPM eigenfunctions; otherwise, we retain the single selected eigenfunction.

\subsection{Localized approximate eigenfunctions and residual tests}
\label{sec:numerical-direct}

\subsubsection{Local Bloch data and effective quantities}
\label{sec:numerical-local-data}

We first compute the eigenpairs of the local Bloch family $h(k,X)$ defined in
\eqref{eq:bloch-family} using the plane-wave basis
\[
  \{e^{2\pi\ii nx}:|n|\le N_B\},\qquad N_B=40,
\]
for sampled quasi-momenta $k\in[-\pi,\pi)$ and disregistries $X\in[0,1)$.

\begin{figure}[htbp]
  \centering
  \IfFileExists{figures/fig1.pdf}{%
    \includegraphics[width=0.70\linewidth]{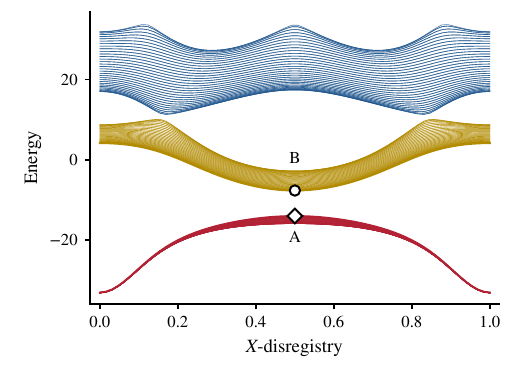}%
  }{%
    \fbox{\parbox[c][1.2in][c]{0.83\linewidth}{\centering
      Production local Bloch-band figure to be linked at integration.}}%
  }
  \caption{Local Bloch band structure of the Gaussian-comb model.
    The first three bands are shown in red, yellow, and blue, respectively.
    Markers A and B indicate the selected local maximum of the first band
    and local minimum of the second band.}
  \label{fig:local-bloch-inputs}
\end{figure}

We select two local extrema for the numerical experiments: Case A is a
local maximum of the first Bloch band $E_1(k,X)$, and Case B is a local
minimum of the second band $E_2(k,X)$. Both are located near
$(k,X)=(-\pi,1/2)$, as illustrated in Figure~\ref{fig:local-bloch-inputs}.

At each selected point $(k_0,X_0)$, the corresponding finite Bloch
eigenpair provides numerical approximations of $e_0$ and the periodic
mode $w$. The Hessian $D$ in \eqref{eq:local-band-expansion} is computed from analytic derivatives of the finite Bloch matrix and its eigenpairs. Here $D_{ab}=\partial_a\partial_b E_j(k_0,X_0)$ for $a,b\in\{k,X\}$.  Thus
\[
D=\begin{pmatrix}
    D_{kk} & D_{kX}\\D_{Xk}&D_{XX}.
\end{pmatrix}
\]

To evaluate the correction $\widetilde M$ in \eqref{eq:scalar-M}, let
$(E_{j'},w_{j'})=(E_{j'}(k_0,X_0),w_{j'}(k_0,X_0))$ denote the eigenpairs of the discretized Bloch operator at the selected critical point. Here $j$ indexes the selected band, and all operator derivatives in the following sum are evaluated at the selected critical point $(k_0,X_0)$:
\[
\widetilde M_{N_B}
=\operatorname{Im}\sum_{j'\neq j}
\frac{
\left\langle w_j,(\partial_X h)w_{j'}\right\rangle
\left\langle w_{j'},(\partial_k h)w_j\right\rangle
}{
E_{j'}-E_j
}.
\]
The derivatives and inner products are represented in the truncated plane-wave basis. The zero-excitation oscillator energy $\mu_\star$ is then obtained from $D$ and
the computed correction using \eqref{eq:effective-pair}.
Table~\ref{tab:local-effective-data} summarizes the local spectral data
and effective quantities for the two cases.

\begin{table}[t]
  \centering
  \caption{Local spectral data and effective quantities obtained from the finite Bloch computations for Cases A and B. The gap is the separation from the nearest other eigenvalue at the selected location. The mixed Hessian entries $D_{kX}$ are negligible at the reported precision.}
  \label{tab:local-effective-data}
  \small
  \setlength{\tabcolsep}{6pt}
  \begin{tabular}{@{}c r r r r r r@{}}
    \toprule
    Case & $e_0$ & Gap & $D_{kk}$ & $D_{XX}$ & $\widetilde M$ & $\mu_\star$ \\
    \midrule
    A & $-14.05$ & $6.38$ & $-1.43$ & $-132.01$ & $-6.02$ & $-12.90$ \\
    B & $-7.66$  & $6.38$ & $2.62$ & $210.26$ & $1.49$ & $13.22$ \\
    \bottomrule
  \end{tabular}
\end{table}
The selected local extrema, together with the spectral gaps and definite
Hessians in Table~\ref{tab:local-effective-data}, provide numerical support
for Assumption~\ref{ass:critical}. These data determine the effective
Hamiltonians used to construct the localized approximate eigenfunctions
in the next subsection.

\subsubsection{Construction of localized approximate eigenfunctions}
\label{sec:numerical-construction}

For each case, the effective envelope $v_\star$ is computed by solving
the eigenvalue problem for $\mathcal H_{\mathrm{eff}}$ in \eqref{eq:Heff}
using second-order centered finite differences in $y$. Since the
effective envelope has Gaussian decay, we truncate the $y$-domain to
$(-4,4)$, impose homogeneous Dirichlet boundary conditions, and use
$\Delta y=1/128$. The resulting numerical eigenfunction is used to
construct the profiles, while $E_{\mathrm{eff}}$ is computed from
$\mu_\star$ using \eqref{eq:effective-pair}--\eqref{eq:effective-energy}.

Using the computed Bloch mode $w$ and effective envelope $v_\star$, the
profiles $U_0$, $U_1$, and $U_2$ are constructed as in
\eqref{eq:U0}--\eqref{eq:U2}. Their plane-wave coefficients in $x$ are
computed on the finite-difference grid in $y$. At each physical
coordinate $x$, these coefficients are interpolated to $y=\sqrt{\varepsilon}\left(x-{X_0}/{\varepsilon}\right)$ using natural cubic splines, and the corresponding plane waves are
summed in $x$. The resulting profiles are combined with the scaling,
Bloch phase, and cutoff in \eqref{eq:Q-states} to obtain $Q_0(x)$,
$Q_{01}(x)$, and $Q_{012}(x)$.

\subsubsection{Residual evaluation}
\label{sec:numerical-direct-tests}

To evaluate the residuals of $Q_0$, $Q_{01}$, and $Q_{012}$ under
$H_\varepsilon$, we use a uniform grid in the physical coordinate $x$
over the interval $[x_c-W_\varepsilon,x_c+W_\varepsilon)$, centered at
$x_c=X_0/\varepsilon$:
\begin{equation}\label{eq:physical-grid}
  x_n=x_c-W_\varepsilon+n\Delta x,\qquad
  \Delta x=\frac{2W_\varepsilon}{N_x},\qquad
  n=0,\ldots,N_x-1.
\end{equation}
For $\varepsilon=\varepsilon_j$ in \eqref{eq:numerical-eps-sequence}, we choose
$W_\varepsilon=2.6\varepsilon^{-41/80}$ to cover the support of the cutoff
$\chi_\varepsilon$ defined in \eqref{eq:chi-scaled}, with $N_x=2^{16+j}$ grid points.

For a function $f$ sampled on this grid, we use the discrete $L^2$ norm
\begin{equation}\label{eq:physical-L2-norm}
  \|f\|_{\Delta x}^2
  =\Delta x\sum_{n=0}^{N_x-1}|f(x_n)|^2.
\end{equation}
The normalized residual under the original Hamiltonian $H_\varepsilon$
is computed as
\begin{equation}\label{eq:numerical-Q-residual}
  R(Q;\varepsilon)
  =\frac{\|(H_\varepsilon-E_{\mathrm{eff}})Q\|_{\Delta x}}
         {\|Q\|_{\Delta x}},
  \qquad Q\in\{Q_0,Q_{01},Q_{012}\},
\end{equation}
The kinetic term in $H_\varepsilon Q$ is evaluated by Fourier spectral
differentiation. For each case and each $\varepsilon$, the same effective
energy $E_{\mathrm{eff}}$ is used for all three approximations.

Table~\ref{tab:direct-residuals} reports the residuals for the four values
of $\varepsilon$ in \eqref{eq:numerical-eps-sequence}, together with the
observed successive-halving orders for $Q_{012}$,
\begin{equation}\label{eq:direct-halving-order}
  p_j=\log_2\left(
     \frac{R(Q_{012};\varepsilon_{j-1})}
          {R(Q_{012};\varepsilon_j)}
  \right),\qquad j=1,2,3.
\end{equation}
\begin{table}[htbp]
  \centering
  \caption{Normalized direct residuals under the original Hamiltonian
    $H_\varepsilon$ at the effective energy. The observed orders
    $p_j$ correspond to successive halvings for $Q_{012}$.}
  \label{tab:direct-residuals}
  \small
  \setlength{\tabcolsep}{5pt}
  \begin{tabular}{@{}c c r r r c@{}}
    \toprule
    Case & $\varepsilon/\varepsilon_0$
         & $R(Q_0;\varepsilon)$ & $R(Q_{01};\varepsilon)$
         & $R(Q_{012};\varepsilon)$ & $p_j$ \\
    \midrule
    \multirow{4}{*}{A} & $1$   & $9.45\times10^{-1}$ & $9.47\times10^{-1}$
        & $4.88\times10^{-1}$ & -- \\
      & $1/2$ & $6.65\times10^{-1}$ & $4.84\times10^{-1}$
        & $1.77\times10^{-1}$ & $1.46$ \\
      & $1/4$ & $4.69\times10^{-1}$ & $2.44\times10^{-1}$
        & $6.36\times10^{-2}$ & $1.48$ \\
      & $1/8$ & $3.31\times10^{-1}$ & $1.23\times10^{-1}$
        & $2.26\times10^{-2}$ & $1.49$ \\
    \midrule
    \multirow{4}{*}{B} & $1$   & $4.74$ & $2.08$ & $9.83\times10^{-1}$ & -- \\
      & $1/2$ & $3.40$ & $1.06$ & $3.57\times10^{-1}$ & $1.46$ \\
      & $1/4$ & $2.42$ & $5.37\times10^{-1}$
        & $1.28\times10^{-1}$ & $1.49$ \\
      & $1/8$ & $1.72$ & $2.70\times10^{-1}$
        & $4.49\times10^{-2}$ & $1.51$ \\
    \bottomrule
  \end{tabular}
\end{table}

For both cases, $Q_{012}$ yields the smallest residual at every tested
$\varepsilon$. The first correction also reduces the residual, except in
Case A at $\varepsilon=\varepsilon_0$. The observed successive-halving orders for $Q_{012}$ range from 1.46 to 1.51, suggesting a residual decay of approximately order $3/2$ over the tested range.

\subsection{Cross-validation with IWFPM}
\label{sec:numerical-iwfpm-comparison}

\subsubsection{IWFPM eigenpairs and convergence checks}
\label{sec:numerical-iwfpm-references}

IWFPM computes eigenpairs of a finite discretization of the original Hamiltonian $H_\varepsilon$, without relying on the local asymptotic expansion used in Section~\ref{sec:numerical-direct}. For Cases A and B, we use the corresponding Bloch quasi-momentum \(k_0\) in the IWFPM discretization, as in \eqref{eq:shifted-fourier-representation}, and assess the numerical accuracy through separate refinements in \(K\) and \(L\). 

To compute eigenpairs near \(E_{\mathrm{eff}}\), we use the generalized Davidson +k (GD+k) method implemented in PRIMME \cite{StaMcC10}. We employ a Gaussian block-Jacobi preconditioner with shift \(E_{\mathrm{eff}}\) and regularization parameter 0.1. The nominal solver tolerance is set to \(10^{-12}\), with a custom stopping criterion requiring the estimated absolute Ritz residual norm to be at most \(10^{-11}\).

Among the computed eigenpairs, we retain \((\lambda_I,\widetilde{\mathscr U}_I)\) with \(\lambda_I\) closest to \(E_{\mathrm{eff}}\) and reconstruct the corresponding function \(u_I\) via \eqref{eq:iwfpm-reconstruction}. To assess its accuracy in physical space, we use the grid \eqref{eq:physical-grid} and the weighted discrete $L^2$ norm
\begin{equation}\label{eq:numerical-weighted-norm}
  \|f\|_{\Delta x,\rho}^2
  =\Delta x\sum_{n=0}^{N_x-1}\rho(x_n)|f(x_n)|^2.
\end{equation}
Here, $\rho$ is a smooth weight equal to one for $|x-x_c|\leq 2\varepsilon^{-41/80}$, covering the support of $\chi_\varepsilon$ in \eqref{eq:chi-scaled}, and zero for $|x-x_c|\geq W_\varepsilon$, with a smooth exponential transition in between. The normalized residual under the original Hamiltonian, evaluated at the computed eigenvalue $\lambda_I$, is
\begin{equation}\label{eq:numerical-I-residual}
  R_I^{\mathrm{own}}
  =\frac{\|(H_\varepsilon-\lambda_I)u_I\|_{\Delta x,\rho}}
         {\|u_I\|_{\Delta x,\rho}}.
\end{equation}

Table~\ref{tab:iwfpm-refinement} shows that the weighted physical residual decreases rapidly under separate refinements in $K$ and $L$. At $(K,L)=(36,128)$, the residuals reach $2.96\times10^{-11}$ for Case A and $1.78\times10^{-11}$ for Case B. For both cases at all four tested values of $\varepsilon$, the selected eigenpairs have weighted physical residuals below $10^{-10}$ on both the original and doubled physical grids.
\begin{table}[htbp]
  \centering
  \caption{Reconstructed physical residuals $R_I^{\mathrm{own}}$ under
    separate $K$- and $L$-refinements at $\varepsilon=\varepsilon_0/8$.}
  \label{tab:iwfpm-refinement}
  \small
  \setlength{\tabcolsep}{8pt}
  \begin{tabular}{@{}l r r r r@{}}
    \toprule
    Refinement & $K$ & $L$ & Case A & Case B \\
    \midrule
    \multirow{4}{*}{Fixed $L=128$} & 16 &128 & $3.04\times10^{-3}$ & $1.67\times10^{-3}$ \\
                  & 24 &128 & $1.72\times10^{-6}$ & $7.68\times10^{-7}$ \\
                  & 32 &128 & $5.07\times10^{-10}$ & $1.84\times10^{-10}$ \\
                  & 36 &128 & $2.96\times10^{-11}$ & $1.78\times10^{-11}$ \\
    \midrule
    \multirow{4}{*}{Fixed $K=36$} & 36 &32 & $8.45\times10^{-2}$ & $2.39\times10^{-1}$ \\
                 & 36 &64 & $1.72\times10^{-3}$ & $3.19\times10^{-3}$ \\
                 & 36 &96 & $1.05\times10^{-6}$ & $1.03\times10^{-6}$ \\
                 & 36 &128 & $2.96\times10^{-11}$ & $1.78\times10^{-11}$ \\
    \bottomrule
  \end{tabular}
\end{table}

\subsubsection{Energy and wavefunction comparisons}
\label{sec:numerical-physical-comparison}

We now compare the energies and local wavefunctions obtained from the effective construction and IWFPM. For the wavefunction comparison, both functions are normalized using the weighted norm from \eqref{eq:numerical-weighted-norm}:
\begin{equation}\label{eq:numerical-normalized-fields}
  Q_{012}^{\mathrm{norm}}
  =\frac{Q_{012}}{\|Q_{012}\|_{\Delta x,\rho}},\qquad
  u_I^{\mathrm{norm}}=\frac{u_I}{\|u_I\|_{\Delta x,\rho}}.
\end{equation}
We then define the energy discrepancy and the wavefunction distance by
\begin{align}\label{eq:numerical-dpsi}
  d_E=|\lambda_I-E_{\mathrm{eff}}|,\qquad
  d_\psi=\min_{\theta\in\mathbb R}
     \|Q_{012}^{\mathrm{norm}}-e^{i\theta}u_I^{\mathrm{norm}}\|_{\Delta x,\rho}.
\end{align}
The minimization removes the arbitrary global phase of the eigenfunction.

Table~\ref{tab:iwfpm-comparison} shows that both $d_E$ and $d_\psi$ decrease as $\varepsilon$ is reduced. In both cases, the energy discrepancies are approximately quartered at each halving of $\varepsilon$.

\begin{table}[htbp]
  \centering
  \caption{Energy and local physical-state comparisons for Cases A and B,
    with $K=36$ and $L$ specified for each $\varepsilon$.}
  \label{tab:iwfpm-comparison}
  \small
  \setlength{\tabcolsep}{4.6pt}
  \begin{tabular}{@{}c r r r r r@{}}
    \toprule
    $\varepsilon/\varepsilon_0$ & $L$
      & \multicolumn{2}{c}{Case A}
      & \multicolumn{2}{c}{Case B} \\
    \cmidrule(lr){3-4}\cmidrule(l){5-6}
    & & $d_E$ & $d_\psi$ & $d_E$ & $d_\psi$ \\
    \midrule
    $1$   & 80  & $2.04\times10^{-3}$ & $7.61\times10^{-3}$
                & $3.28\times10^{-4}$ & $2.68\times10^{-3}$ \\
    $1/2$ & 96  & $5.22\times10^{-4}$ & $3.49\times10^{-3}$
                & $8.21\times10^{-5}$ & $1.07\times10^{-3}$ \\
    $1/4$ & 112 & $1.32\times10^{-4}$ & $1.65\times10^{-3}$
                & $2.06\times10^{-5}$ & $4.42\times10^{-4}$ \\
    $1/8$ & 128 & $3.31\times10^{-5}$ & $7.88\times10^{-4}$
                & $5.14\times10^{-6}$ & $1.85\times10^{-4}$ \\
    \bottomrule
  \end{tabular}
\end{table}

\begin{figure}[htbp]
  \centering
  \includegraphics[width=0.95\linewidth]{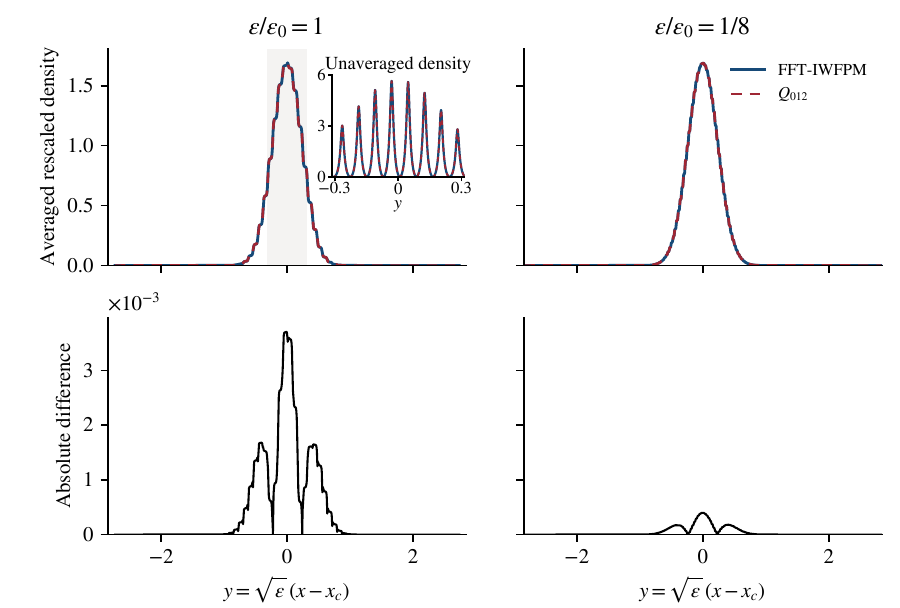}
  \caption{Physical-space comparison between the localized approximate
    eigenfunction $Q_{012}$ and the corresponding IWFPM eigenfunction
    in Case B.
    Top: locally averaged rescaled density profiles, with an inset showing the unaveraged densities near the localization center. Bottom: absolute differences between the averaged densities.}
  \label{fig:small-physical-comparison}
\end{figure}

To examine the local spatial structure, we use the coordinate
$y=\sqrt{\varepsilon}(x-x_c)$ and the rescaled density for
$u=Q_{012}^{\mathrm{norm}}$ or $u_I^{\mathrm{norm}}$:
\begin{equation}\label{eq:numerical-rescaled-density}
  p_\varepsilon^u(y)
  =\frac{1}{\sqrt\varepsilon}
   \left|u\!\left(x_c+\frac{y}{\sqrt\varepsilon}\right)\right|^2.
\end{equation}
To reveal the slowly varying envelope, we average the density over one microscopic period:
\[
\overline{p}_\varepsilon^u(y)
=\int_{-1/2}^{1/2}p_\varepsilon^u(y+\sqrt{\varepsilon}\,t)\,dt.
\]
Figure~\ref{fig:small-physical-comparison} shows closely matching averaged envelopes at both values of $\varepsilon$, with smaller differences at $\varepsilon=\varepsilon_0/8$. Their similar widths in the rescaled coordinate are consistent with the $O(\varepsilon^{-1/2})$ localization scale, while the inset reveals the underlying microscopic oscillations.

\subsection{Fourier structure and slow-index window selection}
\label{sec:fourier-structure}
\begin{figure}[htbp]
\centering
\includegraphics[width=0.75\linewidth]{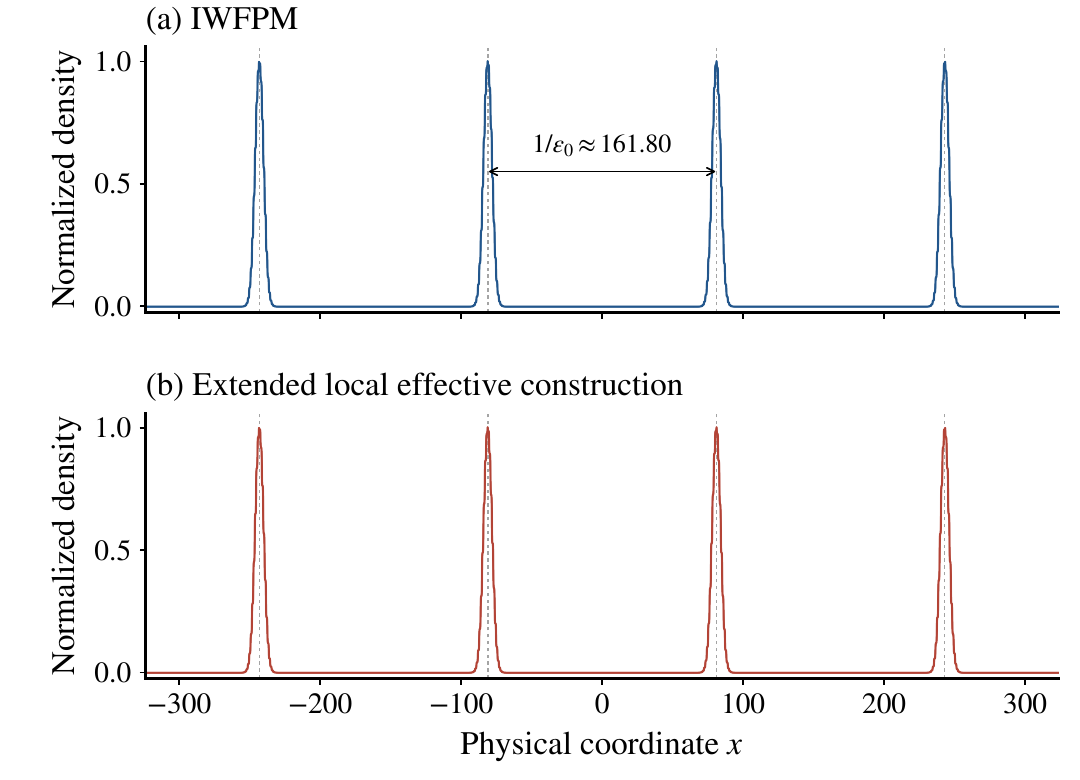}
\caption{Density profiles for Case B at
$\varepsilon=\varepsilon_0$ on
$[-2/\varepsilon_0,2/\varepsilon_0]$.
(a) IWFPM approximation.
(b) The local effective construction extended across repeated localization centers. Dashed lines indicate
$x_n=(X_0+n)/\varepsilon_0$. The horizontal arrow indicates the predicted spacing
$1/\varepsilon_0\approx161.80$ between adjacent centers.}
\label{fig:wide-density}
\end{figure}

Section~\ref{sec:numerical-iwfpm-comparison} compared the localized approximation and the IWFPM eigenfunctions near a single localization center. Over a larger physical interval, however, the IWFPM density exhibits repeated localized peaks. We now examine how the periodized localized construction in Section~\ref{sec:lattice-fourier-correspondence} captures this extended structure and how its Fourier representation can guide the choice of the IWFPM slow-index truncation parameter $L$. The lattice construction predicts repeated envelope centers at
\[
x_n=\frac{X_0+n}{\varepsilon},
\qquad n\in\mathbb Z,
\]
with separation $1/\varepsilon$. Figure~\ref{fig:wide-density} compares the IWFPM density with the phase-aligned lattice sum of the uncutoff local modal profiles. To display the slowly varying envelopes, both densities are averaged over $[x-1/2,x+1/2]$ and normalized by their respective maxima on the plotted interval. The four peaks in each density lie near the predicted centers, with neighboring spacing approximately $1/\varepsilon_0\approx161.80$.

We next examine the Fourier structure of the finite IWFPM eigenfunctions. The index correspondence \eqref{eq:lattice-iwfpm-index-correspondence} identifies $\ell=k_1+k_2$ and $r=k_2$ as the microscopic and slow Fourier indices, respectively. Proposition~\ref{prop:slow-index-cutoff} predicts a slow-index truncation parameter $L_\delta(\varepsilon)=C_\delta/\sqrt{\varepsilon}+O(1)$ for the periodized localized construction. We now test this predicted scaling against the independently computed IWFPM eigenfunctions. Using the Fourier coefficients $\widetilde{\mathscr U}_I$ from Section~\ref{sec:numerical-iwfpm-comparison}, we define the normalized Fourier mass
\[
M_{u_I}(k_1,k_2)
=
\frac{
|(\widetilde{\mathscr U}_I)_{k_1,k_2}|^2
}{
\displaystyle
\sum_{\boldsymbol k\in\mathcal K_{K,L}}
|(\widetilde{\mathscr U}_I)_{\boldsymbol k}|^2
},
\qquad
(k_1,k_2)\in\mathcal K_{K,L}.
\]
\begin{figure}[htbp]
  \centering
  \includegraphics[width=0.95\linewidth]{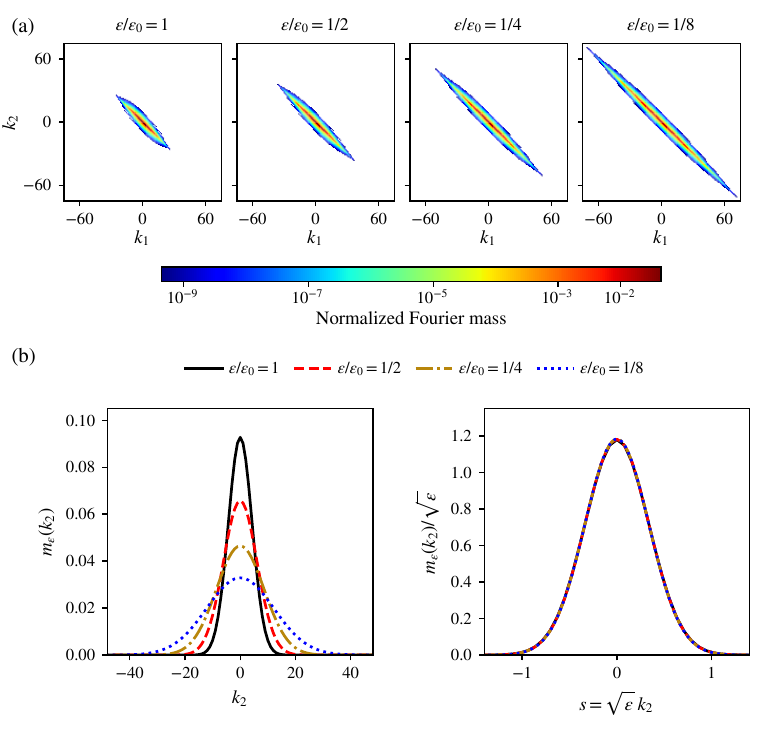}
  \caption{Fourier-mass distributions of the finite IWFPM
eigenfunctions in Case B for
$\varepsilon/\varepsilon_0=1,1/2,1/4,1/8$.
(a) Normalized two-dimensional Fourier mass.
(b) Slow-index distributions $m_\varepsilon(k_2)$
and their rescaled profiles $f_\varepsilon(s)$.}
  \label{fig:fourier-mass}
\end{figure}

Figure~\ref{fig:fourier-mass}(a) illustrates the diagonal Fourier concentration underlying the IWFPM window in Section~\ref{sec:pm-iwfpm}, with the mass extending further along the slow index $k_2$ as $\varepsilon$ decreases. To examine the predicted scaling, we sum over $k_1$ and introduce the rescaled distribution:
\[
m_\varepsilon(k_2)
=
\sum_{\substack{k_1\\
(k_1,k_2)\in\mathcal K_{K,L}}}
M_{u_I}(k_1,k_2),
\qquad
s=\sqrt{\varepsilon}\,k_2,
\qquad
f_\varepsilon(s)
=
\frac{m_\varepsilon(k_2)}{\sqrt{\varepsilon}}.
\]
Figure~\ref{fig:fourier-mass}(b) shows that the distributions broaden along $k_2$ as $\varepsilon$ decreases, whereas the rescaled profiles nearly coincide. These observations are consistent with the Fourier-mass scaling derived for the periodized construction in \(\eqref{eq:slow-index-mass-asymptotic}\).

We now compare the Fourier-mass distribution of the IWFPM eigenfunction with that obtained by periodizing the localized approximate eigenfunctions of Section~\ref{sec:effective-localized}, following the construction in Section~\ref{sec:lattice-fourier-correspondence}. As in Figure~\ref{fig:wide-density}, we omit the cutoff $\chi_\varepsilon$ when computing the Fourier coefficients of the localized profiles. Writing $U_{j,\ell}(y)$ for the microscopic Fourier coefficients of $U_j(x,y)$, we set
\[
b_{\ell,\varepsilon}(y)
=
U_{0,\ell}(y)
+\sqrt{\varepsilon}\,U_{1,\ell}(y)
+\varepsilon U_{2,\ell}(y).
\]
By \eqref{eq:lattice-slow-fourier-coeff}, omitting the cutoff gives the corresponding Fourier coefficients
\[
a_{\ell,r}
=
\varepsilon^{3/4}e^{-2\pi irX_0}
\int_{\mathbb R}
b_{\ell,\varepsilon}(y)
e^{-2\pi ir\sqrt{\varepsilon}y}\,dy.
\]
Using the index correspondence \eqref{eq:lattice-iwfpm-index-correspondence}, we define
\[
M_{\mathrm{lat}}(k_1,k_2)
=
\frac{|a_{k_1+k_2,k_2}|^2}
{\displaystyle\sum_{\ell,r}|a_{\ell,r}|^2}.
\]

To quantify the agreement, we compare both the slow-index truncation parameters and the full Fourier-mass distributions. Following Proposition~\ref{prop:slow-index-cutoff}, let $L_\delta(M)$ be the smallest positive integer such that
\[
\sum_{\substack{k_1\in\mathbb Z\\
-L_\delta(M)\le k_2<L_\delta(M)}}
M(k_1,k_2)
\ge 1-\delta,
\qquad \delta=10^{-8}.
\]
We also measure the difference between the two distributions by their total variation distance,
\[
d_{\mathrm{mass}}
=
\frac12
\sum_{(k_1,k_2)\in\mathbb Z^2}
\left|
M_{\mathrm{lat}}(k_1,k_2)
-
M_{u_I}(k_1,k_2)
\right|.
\]
These comparisons are summarized in Table~\ref{tab:fourier-mass-comparison}.
\begin{table}[htbp]
\centering
\caption{Slow-index truncation parameters and Fourier-mass discrepancies for Case B,
with $\delta=10^{-8}$.}
\label{tab:fourier-mass-comparison}
\begin{tabular}{ccccc}
\hline
$\varepsilon/\varepsilon_0$
&
$L_\delta(M_{\mathrm{lat}})$
&
$L_\delta(M_{u_I})$
&
$\sqrt{\varepsilon}L_\delta(M_{\mathrm{lat}})$
&
$d_{\mathrm{mass}}$
\\
\hline
$1$   & 25 & 25 & 1.97 & $1.07\times10^{-3}$ \\
$1/2$ & 35 & 35 & 1.95 & $5.03\times10^{-4}$ \\
$1/4$ & 50 & 50 & 1.97 & $2.34\times10^{-4}$ \\
$1/8$ & 70 & 70 & 1.95 & $1.07\times10^{-4}$ \\
\hline
\end{tabular}
\end{table}

We now test the quantitative prediction of Proposition~\ref{prop:slow-index-cutoff}. With $\omega=\sqrt{\det D}$, the one-dimensional Gaussian envelope satisfies
\begin{equation}\label{eq:slow_index_hessian_constant}
\bigl|\mathcal F_y[v_\star](2\pi t)\bigr|^2\propto e^{-\nu t^2},\qquad
\nu=\frac{4\pi^2\omega}{|D_{XX}|},\qquad
C_\delta=\frac{\operatorname{erfc}^{-1}(\delta)}{\sqrt\nu}.
\end{equation}
Using the Case B Hessian from Table~\ref{tab:local-effective-data} gives $C_{10^{-8}}\approx1.93$. For each \(\varepsilon\), we use the Gaussian Fourier-mass distribution \(e^{-\nu\varepsilon r^2}\) to determine the smallest \(L\) such that the window \(-L\le r<L\) contains at least \(1-10^{-8}\) of the total mass. This gives \(L=25,35,50,70\) for the four tested parameters, exactly matching the values obtained from both Fourier-mass distributions in Table~\ref{tab:fourier-mass-comparison}. The discrepancy \(d_{\mathrm{mass}}\) also decreases as \(\varepsilon\) is reduced.

We also examine the effect of the spatial cutoff $\chi_\varepsilon$
on the slow-index Fourier-mass distributions. Compared with the uncutoff profiles used in Table~\ref{tab:fourier-mass-comparison}, the resulting distributions differ by $8.40\times10^{-6}$ to $1.32\times10^{-5}$ in total variation, while the four values of $L_\delta=25,35,50,70$ remain unchanged.

As a further test of the predicted truncation width, we consider
Case B at $\varepsilon=\varepsilon_0/8$ and solve the finite IWFPM
eigenvalue problem with $(K,L)=(36,70)$. Relative to the numerical reference at $(36,128)$, the energy difference and the weighted wavefunction distance are $7.42\times10^{-9}$ and $1.52\times10^{-4}$, respectively, while the weighted physical residual is $9.60\times10^{-4}$. The Fourier-mass prediction thus provides a practical starting choice for $L$, which can be further refined to achieve the desired physical residual accuracy.

\subsection{Larger mismatch parameters}
\label{sec:larger-mismatch}
We now turn to larger mismatch parameters, where the localized approximations no longer yield small physical residuals, while IWFPM still produces numerical states with small residuals on the tested intervals and markedly different spatial profiles. We consider three values of $\alpha$:
\begin{equation}
\label{eq:large-alpha-values}
\alpha_1=\frac{\sqrt5-1}{10},\qquad
\alpha_2=\frac{3(\sqrt5-1)}{10},\qquad
\alpha_3=\frac{\sqrt5-1}{2}.
\end{equation}

We use the second-band example (Case B) from Section~\ref{sec:numerical-direct} as a representative test case. Using the same local Bloch data and effective quantities, we first evaluate the direct physical residuals of $Q_0$, $Q_{01}$, and $Q_{012}$ under $H_\alpha$ at the corresponding effective energy $E_{\mathrm{eff}}$. The results are reported in Table~\ref{tab:large-alpha-direct-residual}.

\begin{table}[htbp]
\centering
\caption{Normalized direct residuals of the localized
approximate eigenfunctions for three larger
values of $\alpha$.}
\label{tab:large-alpha-direct-residual}
\begingroup
\renewcommand{\arraystretch}{1.15}
\begin{tabular}{cccc}
\hline
$\alpha$ &
$R(Q_0;\alpha)$ &
$R(Q_{01};\alpha)$ &
$R(Q_{012};\alpha)$ \\
\hline
$\alpha_1$ & 15.12 & 23.28 & 44.77 \\
$\alpha_2$ & 13.61 & 36.92 & 123.45 \\
$\alpha_3$ & 21.67 & 62.52 & 181.92 \\
\hline
\end{tabular}
\endgroup
\end{table}

Table~\ref{tab:large-alpha-direct-residual} shows that all three approximations have large residuals, which increase rather than decrease as the correctors are added. Thus, the low-order expansion about $\alpha_{\mathrm{ref}}=0$ does not provide a small-residual approximation at these parameters.

\begin{figure}[htbp]
\centering
\includegraphics[width=0.90\linewidth]{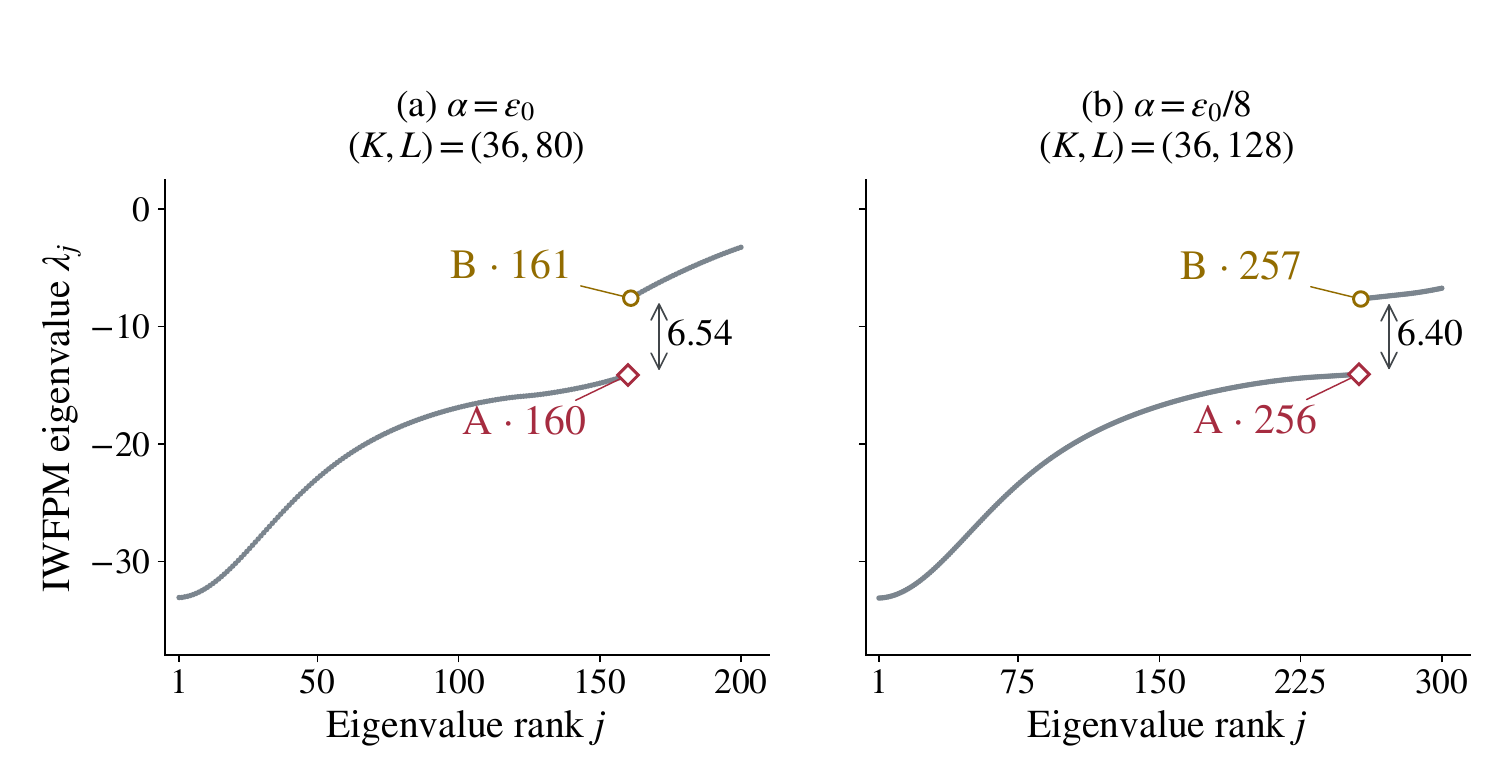}
\caption{Ordered eigenvalues of the finite IWFPM matrices for (a) $\alpha=\varepsilon_0$ with $(K,L)=(36,80)$ and (b) $\alpha=\varepsilon_0/8$ with $(K,L)=(36,128)$. The selected Case A and Case B eigenvalues occur at ranks $2L$ and $2L+1$, respectively.}
\label{fig:iwfpm_rank_selection}
\end{figure}

We use the ordering of the finite IWFPM eigenvalues to select representative states at larger mismatches. In the four small-mismatch calculations of Section~\ref{sec:numerical-iwfpm-comparison}, the selected Case A and Case B states occur at ranks $2L$ and $2L+1$, respectively, as illustrated for $\alpha=\varepsilon_0$ and $\varepsilon_0/8$ in Figure~\ref{fig:iwfpm_rank_selection}. This observed ordering motivates selecting rank $2L+1$ for each larger-mismatch example, rather than relying on proximity to $E_{\mathrm{eff}}$.

For each truncation $(K,L)$, we apply the near-degeneracy criterion \eqref{eq:near_degenerate_cluster} to the selected eigenvalue $\lambda_\star=\lambda_{2L+1}$. The target rank and the number of eigenvalues in the window are verified by independent eigenvalue counts. When $J_\delta$ contains more than one index, we consider real linear combinations of the corresponding IWFPM eigenfunctions,
\[
u_a(x)=\sum_{j\in J_\delta}a_j u_j(x),
\qquad a_j\in\mathbb R.
\]
The eigenvector phases are fixed so that their Fourier coefficients are real, ensuring reflection symmetry of the resulting densities. When $J_\delta$ contains only one index, we retain the selected eigenfunction.

With the target energy $\lambda_\star$ fixed, we define the
normalized physical residual on the intervals
\[
I_s=[x_c-s,x_c+s],\qquad
x_c=\frac{X_0}{\alpha},\qquad s\in\{64,128\},
\]
by
\[
R_s(u)=
\frac{\|(H_\alpha-\lambda_\star)u\|_{L^2(I_s)}}
{\|u\|_{L^2(I_s)}}.
\]
The coefficients are determined by minimizing $R_{64}(u_a)$
over nonzero real coefficient vectors $a$ through a generalized
eigenvalue problem. For the resulting approximation $u_I$,
we further evaluate $R_{128}(u_I)$ on the larger interval
without changing the coefficients.

We fix $K=48$ for all three examples. For $\alpha_1$, the choice $L=512$ gives $|J_\delta|=5$, with residuals $R_{64}(u_I)=1.80\times10^{-9}$ and
$R_{128}(u_I)=1.23\times10^{-8}$. For $\alpha_2$, $L=384$ gives $|J_\delta|=3$ and residuals of $2.76\times10^{-10}$ and $2.83\times10^{-10}$, respectively. For $\alpha_3$, $L=64$ gives $|J_\delta|=1$, with both residuals approximately $6.81\times10^{-11}$.
\begin{figure}[htbp]
\centering
\includegraphics[width=0.95\linewidth]{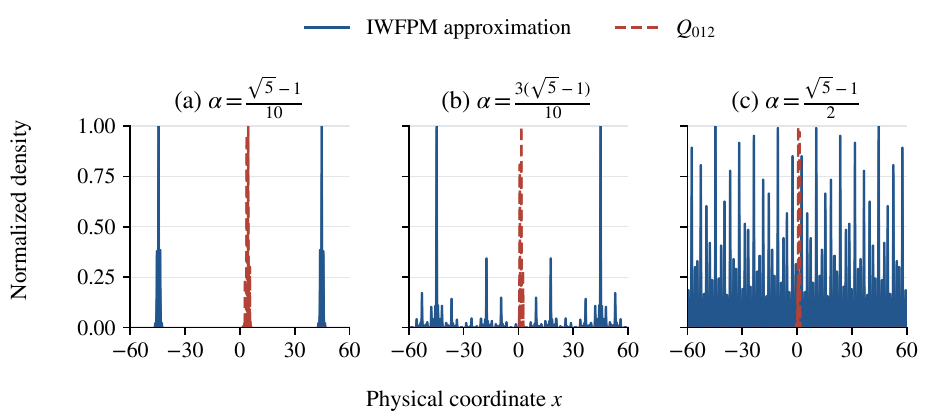}
\caption{Density profiles of $Q_{012}$ and the finite IWFPM approximations for three larger mismatch parameters. Each density is divided by its maximum on $[-60,60]$.}
\label{fig:large-alpha-density}
\end{figure}

Figure~\ref{fig:large-alpha-density} shows a clear difference in the spatial profiles of the two approximations. While $Q_{012}$ remains concentrated near $x_c=X_0/\alpha$, the IWFPM approximation exhibits two dominant peaks far from this center for $\alpha_1$, several separated peaks for $\alpha_2$, and many peaks across the interval for $\alpha_3$. The energy discrepancy $|\lambda_\star-E_{\mathrm{eff}}|$ also increases, taking values of 0.12, 1.03, and 2.90 for $\alpha_1,\alpha_2,\alpha_3$, respectively.

To assess the robustness of the spatial profiles in Figure~\ref{fig:large-alpha-density}, we perform separate refinements in $K$ and $L$ for all three examples. Taking $\alpha_2$ as an example, we use the approximation computed with $(K,L)=(48,512)$ as the reference function $u_{\mathrm{ref}}$, for which $R_{128}(u_{\mathrm{ref}})=2.88\times10^{-10}$. Analogously to \eqref{eq:numerical-dpsi}, we define the wavefunction distance $d_\psi=\min_{\theta\in\mathbb R}\left\|u_I^{\mathrm{norm}}-
e^{i\theta}u_{\mathrm{ref}}^{\mathrm{norm}}\right\|_{L^2(I_{128})}$. As shown in Table~\ref{tab:large-alpha-refinement}, the distances to the reference function decrease substantially as either $K$ or $L$ is increased. For all three examples, the dominant peak locations and relative peak heights in Figure~\ref{fig:large-alpha-density} remain essentially unchanged under the tested refinements.

\par\vspace{4pt}
\begin{center}
\begin{minipage}{\linewidth}
  \centering
  \makeatletter\def\@captype{table}\makeatother
  \caption{Wavefunction distances under separate $K$- and $L$-refinements for $\alpha_2$, with $(K,L)=(48,512)$ as the reference truncation.}
  \label{tab:large-alpha-refinement}
  \small
  \setlength{\tabcolsep}{8pt}
  \begin{tabular}{@{}l r r r@{}}
    \toprule
    Refinement & $K$ & $L$ & $d_\psi$ \\
    \midrule
    \multirow{3}{*}{Fixed $L=512$} & 24 & 512 & $1.20\times10^{-4}$ \\
     & 32 & 512 & $5.51\times10^{-9}$ \\
     & 40 & 512 & $1.04\times10^{-10}$ \\
    \midrule
    \multirow{3}{*}{Fixed $K=48$} & 48 & 192 & $4.94\times10^{-4}$ \\
     & 48 & 320 & $8.24\times10^{-7}$ \\
     & 48 & 448 & $7.13\times10^{-8}$ \\
    \bottomrule
  \end{tabular}
\end{minipage}
\end{center}
\vspace{4pt}

The prominent IWFPM peaks in panels (a) and (b) of Figure~\ref{fig:large-alpha-density} lie near some of the repeated-center positions $x_n=(X_0+n)/\alpha$ discussed in Section~\ref{sec:lattice-fourier-correspondence}. In particular, the two dominant peaks for $\alpha_1$, located near $x=\pm44.5$, correspond to $n=-6$ and $n=5$. The repeated-center positions thus remain relevant at larger mismatches, although the localized construction does not predict the distribution of mass among these centers.

To quantify the differences in spatial concentration, we compute the inverse participation ratio (IPR) over a physical interval $I$,
\[
\operatorname{IPR}(u_I;I)=
\frac{\displaystyle\int_I |u_I(x)|^4\,dx}
{\displaystyle\left(\int_I |u_I(x)|^2\,dx\right)^2}.
\]
The IPRs on $[-60,60]$ are approximately $0.418$, $0.139$, and $0.023$ for $\alpha_1,\alpha_2,\alpha_3$, respectively.
\FloatBarrier
\section{Conclusion}\label{sec:conclusion}
We have established a connection between the local effective construction and the Fourier representation used in IWFPM. Under the assumptions of Section 2.3, extending the local construction across repeated localization centers yields a periodic parent representation and a normalized mean-square residual estimate. In particular, the second IWFPM index corresponds to the Fourier index of the slow variable. This correspondence also provides a quantitative prediction for the Fourier truncation in IWFPM. For the one-dimensional Gaussian-comb model, the predicted widths agree with those obtained from finite IWFPM calculations at all four tested small mismatches.

The numerical experiments support this connection in energy, physical space, and Fourier space. For small mismatches, the direct physical residuals of the localized approximations decrease consistently with the theoretical estimate, while independently computed finite IWFPM eigenpairs show close agreement in energy and local wavefunction profiles. Over larger physical intervals, the IWFPM densities exhibit repeated peaks near the predicted centers, and the Fourier-mass distributions of the two approaches show close agreement. At three larger mismatches, the localized approximations have large physical residuals, whereas IWFPM still produces numerical approximations with small residuals on the tested intervals and different spatial profiles. Exploring alternative commensurate references and higher-order local corrections may improve the localized construction, but their effects on accuracy and computational cost remain to be studied. The contrasting spatial profiles observed in Section~\ref{sec:larger-mismatch} motivate further work on tracking spectral states as the mismatch varies and characterizing their localization properties.

\section*{Acknowledgments}
Generative AI tools were used to assist with language editing, numerical implementation, and preliminary checks of manuscript consistency and references. The authors assume responsibility for all content.

\bibliographystyle{siamplain}
\bibliography{references}
\end{document}